%% file: main.tex
\documentclass[english]{article}

\usepackage{xspace,color,comment}

\usepackage{iftex}
\ifPDFTeX
  \usepackage[T1]{fontenc}
  \usepackage{lmodern}
\else
  \usepackage{fontspec}
\fi
\usepackage[margin=1in]{geometry}
\usepackage{amsmath,amssymb,amsthm,mathtools}
\usepackage{graphicx,booktabs,array,enumitem,flafter,placeins,float}
\usepackage{microtype}
\usepackage{bbm}
\usepackage[ruled,vlined]{algorithm2e}
\usepackage[round,authoryear]{natbib}
\usepackage[unicode=true,
 bookmarks=false,
 breaklinks=false,pdfborder={0 0 1},colorlinks=false]
 {hyperref}
\hypersetup{
colorlinks,citecolor=blue,filecolor=blue,linkcolor=blue,urlcolor=blue}
\usepackage{caption}
\newtheorem{theorem}{Theorem}[section]
\newtheorem{lemma}[theorem]{Lemma}

\theoremstyle{definition}

\theoremstyle{remark}

\newcommand{\E}{\mathbb E}
\renewcommand{\P}{\mathbb P}

\usepackage{xcolor}

\definecolor{yxc}{RGB}{255,0,0}

\newcommand{\ind}{\mathbbm{1}}
\newcommand{\F}{F_{\mathsf{score}}}
\newcommand{\ltcvg}{\mathsf{lt}\text{-}\mathsf{miscvg}}
\newcommand{\cvgerr}{\mathsf{cum}\text{-}\mathsf{miscvg}}
\newcommand{\tccvg}{\mathsf{tc}\text{-}\mathsf{miscvg}}
\newcommand{\Ctc}{C_{\mathsf{tc}}}
\newcommand{\Clt}{C_{\mathsf{lt}}}
\newcommand{\alt}{a_{\mathsf{lt}}}
\newcommand{\atc}{a_{\mathsf{tc}}}
\DeclareMathOperator{\clip}{\mathsf{clip}}

\allowdisplaybreaks[4]

\newcommand{\CBIC}{\texttt{Barrier}\texttt{CP}\xspace}
\newcommand{\ACI}{\texttt{ACI}\xspace}
\newcommand{\HT}{\texttt{HT}\xspace}
\newcommand{\CP}{\texttt{CP}\xspace}

\SetCommentSty{bluecomment}

\title{Tradeoff between long-term and training-conditional coverage\\in online conformal prediction}
\author{%
Jiadong Liang\thanks{Department of Statistics and Data Science, the Wharton School, University of Pennsylvania; email: \texttt{\{jdl97,zren,yuxinc\}@wharton.upenn.edu}.}
\and
Zhimei Ren\footnotemark[1]
\and
Yuxin Chen\footnotemark[1]
}
\date{\today}
\begin{document}
\maketitle

\input{sections/00_abstract}


\input{sections/01_introduction}

\input{sections/02_setup}

\input{sections/03_main_results}

\input{sections/05_experiments}
\input{sections/04_related_work}

\input{sections/07_discussion}

\section*{Acknowledgments}

Y.~Chen is supported in part by the Alfred P.~Sloan Research Fellowship,  the ONR grant N00014-25-1-2344, the AFOSR grant FA9550261B178, 
and the Wharton AI \& Analytics Initiative's AI Research Fund. 
Z.~Ren is supported by the NSF grant DMS-2413135
and Wharton Analytics. This work is also supported in part by the NSF under Cooperative Agreement No.~2433450.

\appendix
\input{sections/06_analysis}
\input{appendices/01_barrier_proofs}
\FloatBarrier
\input{appendices/06_hard_truncation}
\input{appendices/04_diagnostics}

\input{appendices/05_aci_ablation}

\bibliographystyle{plainnat}
\bibliography{references}

\end{document}

%% file: sections/00_abstract.tex
\begin{abstract}
Online conformal prediction provides predictive inference for sequential data streams, where the potential lack of exchangeability motivates alternative coverage notions. We study the tradeoff between long-term coverage for arbitrary data streams (which controls time-averaged empirical miscoverage) and training-conditional coverage for i.i.d.~data (which controls miscoverage at each time conditional on past data). Let $T$ denote the time horizon, and suppose an algorithm achieves long-term coverage error and training-conditional root mean squared coverage error at rates $O(T^{-\alt})$ and $O(T^{-\atc})$, respectively. These rates are jointly achievable if and only if
\[
  \atc\le 1/2\qquad \text{and} \qquad \alt+\atc\le1 ,
\]
unveiling a sharp phase transition. While the adaptive conformal inference (\ACI)
algorithm does not achieve the optimal tradeoff between the two rates, we propose an algorithm called \CBIC to achieve it. Numerical experiments are conducted to compare the training-conditional coverage performance of our algorithm with that of several baseline methods.

\end{abstract}

%% file: sections/01_introduction.tex
\section{Introduction}
\label{sec:introduction}

Conformal prediction has established itself as a powerful framework for predictive inference --- the task of using available data samples to construct prediction sets for unseen responses while controlling their coverage. Under exchangeability and related conditions, conformal prediction delivers finite-sample coverage guarantees in a distribution-free fashion~\citep{vovk2005algorithmic,shafer2008,angelopoulos2024theoretical}. In online deployment, however, the data distribution may evolve over time, violating exchangeability and potentially weakening or invalidating the coverage guarantees established under that assumption.

\subsection{Two coverage notions for online conformal prediction}
\label{sec:coverage-intro}

The potential lack of exchangeability in online data motivates the study of alternative coverage notions that allow for inferential guarantees in this scenario. To formalize the setup, consider a data stream $\{(X_t,Y_t)\}_{t\geq 1}$ that arrives sequentially, where $X_t\in \mathcal{X}$ (for some covariate space $\mathcal{X}$) and $Y_t\in \mathbb{R}$ denote the covariate and response at time $t$, respectively. This stream may be generated by a certain stochastic model or even chosen adversarially. At each time $t$, the learner receives the covariate $X_t$ and employs an algorithm fitted to past data $\{(X_{\tau},Y_{\tau})\}_{\tau: \tau <t}$ to form a prediction set $\mathcal C_t(X_t)$ for the yet-to-be-observed response $Y_t$. Once $Y_t$ is revealed, the learner can use this new covariate-response pair to update its prediction set at subsequent times.

Throughout this paper, the target coverage level is set to be $1-\alpha$, where $\alpha\in(0,1)$ is some fixed constant. Prior work has studied different coverage notions under different assumptions on the data stream. We single out two such notions, each suited to a distinct setting and extensively studied in the literature.

\begin{itemize}

\item {\em Long-term coverage for arbitrary data streams.}  
\citet{gibbs2021} introduced the adaptive conformal inference (\ACI) algorithm tailored to online settings, and pioneered the study of long-term coverage guarantees for {\em arbitrary} data sequences. More precisely, define the long-term coverage error through time $T$ as follows:
\begin{align}
\label{eq:defn-intro-long-term-cvg}
\ltcvg(T) \coloneqq \frac{1}{T} \Bigg|\sum_{t=1}^{T}\big(\ind\{ Y_t \notin \mathcal{C}_t(X_t)\} - \alpha\big)\Bigg|
=\Bigg|\alpha - \frac{1}{T} \sum_{t=1}^{T}\ind\{ Y_t \notin \mathcal{C}_t(X_t)\} \Bigg|,
\end{align}
which measures the difference between the target miscoverage level $\alpha$ and the empirical miscoverage frequency. With a suitable learning-rate schedule, \ACI ensures that \citep{gibbs2021,angelopoulos2024}
\begin{align}
    \ltcvg(T) \rightarrow 0 \qquad \text{as }T\rightarrow \infty; 
\end{align}
notably, this coverage guarantee holds for arbitrary data streams, without imposing any assumption on how the data are generated.  Note, however, that it controls only the {\em time-averaged} empirical miscoverage frequency (see the right-hand side of \eqref{eq:defn-intro-long-term-cvg}): over- and under-coverage at different times can offset one another. Consequently, a vanishing $\ltcvg(T)$ does not directly guarantee that the prediction set at any particular time has coverage probability close to $1-\alpha$, conditional on the data used to construct it. 

\item {\em Training-conditional coverage for i.i.d.~data streams.} 
The aforementioned limitation of the long-term coverage notion motivates the exploration of stronger coverage notions that assess predictive performance at each time point. One such notion is training-conditional coverage, defined through the following conditional miscoverage probability
\begin{equation}
\tccvg(t) \coloneqq \P\big( Y_t \notin \mathcal{C}_t(X_t) \mid \text{past data,\,internal randomness}\big).
\label{eq:defn-intro-training-cond-cvg}
\end{equation}
    Here, the probability conditions on all data observed before time $t$ and on the algorithm's internal randomness, while averaging over the randomness of the fresh covariate-response pair $(X_t,Y_t)$.  Such training-conditional guarantees, however, may not be achievable for arbitrary data streams; existing training-conditional results typically relied on more restrictive model assumptions such as independence across time \citep{gibbs2024conformal,angelopoulos2024,liang2026}. For simplicity, the present work studies training-conditional coverage only in the i.i.d.\ setting, where the pairs $(X_t,Y_t)$ are independently generated from a common distribution.

\end{itemize}

\noindent 
Importantly, these two coverage notions offer complementary perspectives on the performance of online conformal prediction. On the one hand, vanishing training-conditional miscoverage error for all sufficiently large $t$ implies vanishing long-term coverage error. However, existing training-conditional guarantees apply only to restricted classes of stochastic data-generating models and do not cover broader settings such as adversarially generated streams. On the other hand, the long-term coverage error can be made to vanish for arbitrary data streams, including adversarial ones, but this guarantee does not control training-conditional coverage at individual time points, the latter of which is often more informative in practice.
This contrast raises natural questions: 
\begin{quote}
{\em How well can a single online conformal prediction algorithm satisfy both coverage objectives in their respective settings?  Does achieving one coverage notion necessarily come at the expense of the other?} 
\end{quote}
Answering these questions can shed light on the tradeoff between algorithmic performance on arbitrary, potentially adversarial data streams and performance in structured stochastic settings such as the i.i.d.\ model.

\begin{figure}[t]
\centering
\includegraphics[width=.55\linewidth]{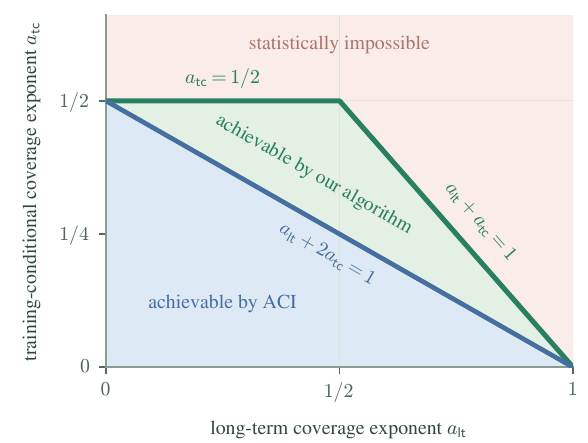}
\caption{
Rate tradeoff between long-term coverage for arbitrary data streams and training-conditional coverage under i.i.d.\ data. For i.i.d.\ settings, our \CBIC algorithm attains all pairs satisfying $\atc\le\min\{1/2,1-\alt\}$ (green and blue regions), while the blue region is achievable by \ACI with suitable stepsizes. The red region indicates rate pairs that cannot be simultaneously achieved by a single algorithm.
}
\label{fig:coverage-tradeoff}
\end{figure}

\subsection{A peek at our contributions}

To facilitate a rigorous study of the fundamental tradeoff between these two coverage notions, we investigate which pairs of convergence rates --- one for each coverage notion in its corresponding setting --- are jointly achievable and which are statistically unattainable. To be more precise, let $T$ denote the time horizon, and suppose that an online conformal prediction algorithm simultaneously achieves
\begin{equation}
\begin{aligned}
\ltcvg(T)&\le O\big( T^{-\alt} \big)
\qquad &&\text{for arbitrary data} \\
\qquad 
\mathsf{RMSE}\big(\tccvg(T)\big)&\le O\big( T^{-\atc} \big)
\qquad &&\text{for i.i.d.~data}
\end{aligned}
\label{eq:coverage-rates-intro}
\end{equation}
for some {\em fixed} exponents $\alt\in [0,1]$ and $\atc\in [0,1]$, where $\mathsf{RMSE}(\cdot)$ denotes the root mean square error. More precise setups and definitions are provided in Section~\ref{sec:setup}. We ask the following question: which exponent pairs $(\alt,\atc)$ can a single online conformal algorithm achieve at once?

Under mild assumptions commonly used for nonconformity scores and prediction intervals, our main result gives a sharp characterization of the tradeoff between $\alt$ and $\atc$,  unveiling a sharp phase transition. Our results can be summarized as follows: 
\begin{align}
(\alt,\atc)\ \text{is }
\begin{cases}
\text{statistically achievable},
    & \text{if }\atc\le 1/2 \ \text{and}\ \alt+\atc\le1,\\[3pt]
\text{statistically impossible},
    & \text{if }\atc>1/2 \ \text{or}\ \alt+\atc>1.
\end{cases}
\end{align}
Figure~\ref{fig:coverage-tradeoff} illustrates this characterization. To establish achievability, we propose Barrier-adjusted Conformal Prediction (\CBIC) --- an algorithm that  employs a barrier function to regulate cumulative coverage error and adjust quantile level prediction --- to provably achieve the optimal rate tradeoff. As another implication, no single algorithm can attain the best rates under both coverage notions; improving the long-term coverage rate beyond \(\alt=1/2\) necessarily weakens the training-conditional coverage guarantee.

\paragraph{Concurrent work \citet{gui2026}.}
As we were finalizing this work, we became aware of the recently posted paper by \citet{gui2026}. This concurrent work also pinned down the joint achievability of long-term and training-conditional coverage and established a sharp characterization of the tradeoff between them under the performance criteria therein. In particular, \citet{gui2026} measured the training-conditional coverage by expected
cumulative disagreement with an exact coverage oracle (to be detailed in Section~\ref{subsec:loss-comparison}), and proposed a hard-truncation rule to achieve the optimal rate under their criteria. We compare the proposed \CBIC with their method and complement their analysis of hard truncation in two ways.
\begin{itemize}
\item Under the same
long-term coverage requirement and for $\alt\in(1/2,1)$, we prove that
\CBIC attains the optimal expected cumulative disagreement rate
$O(T^{\alt})$ as well as the optimal time-averaged RMSE rate
$O(T^{-(1-\alt)})$. 

\item We also prove that the hard-truncation procedure
of \citet{gui2026} has time-averaged RMSE at least
$\Omega(T^{-(1-\alt)/2})$, and is therefore suboptimal under our instantaneous RMSE
criterion.  
Informally, hard truncation
postpones adjusting empirical quantiles until it selects a full or empty prediction set, but each such time incurs a constant squared error. By contrast, \CBIC adjusts the quantile level
proactively before such extreme quantile corrections become necessary. 
\end{itemize}
See Section~\ref{subsec:loss-comparison} for
detailed comparisons.

%% file: sections/02_setup.tex
\section{Problem formulation and assumptions}
\label{sec:setup}

In this section, we formulate the problem formally. As already introduced in Section~\ref{sec:coverage-intro}, we consider a sequential data stream $\{(X_t,Y_t)\}_{t\geq 1}$, and let $T$ denote the time horizon. Throughout this paper, we adopt the following standard notation: for nonnegative sequences $f$ and $g$,
we write $f(T)=O(g(T))$ if $f(T)\le Cg(T)$ and $f(T)=\Omega(g(T))$ if $f(T)\ge Cg(T)$; 
in each case, the bound must hold for all sufficiently large $T$ with some numerical constant $C>0$ independent of $T$.

\paragraph{Nonconformity scores and prediction intervals.}
In conformal prediction, prediction intervals are typically constructed with the aid of nonconformity scores. Let $s: \mathcal{X}\times \mathbb{R}\rightarrow \mathbb{R}$ denote a measurable nonconformity score function. 
Throughout, we treat $s(\cdot,\cdot)$ as fixed (e.g.,  
pretrained on an independent dataset).
For a covariate $x$ and candidate response $y$, the score $s(x,y)$ measures how well $y$ agrees with the model's prediction for $x$, with larger values indicating poorer agreement. A common example is the absolute residual score
$s(x,y)=|y-\mu(x)|$, where $\mu(x)$ is the model's prediction for $x$.
We assume throughout that the prediction set $\mathcal C_t(\cdot)$ constructed at time $t$ takes the form
\begin{align}
\mathcal C_t(x)=\{y:s(x,y)\le q_t\},
\label{eq:Ct-x-form}
\end{align}
where the threshold $q_t\in\mathbb{R}\cup\{\pm\infty\}$ is chosen at time $t$. Throughout, we assume that the prediction-set rule $\mathcal{C}_t(\cdot)$ is non-anticipating: it depends only on information available before time $t$ and on the algorithmic randomness (denoted by $U\sim \mathsf{Unif}(0,1)$) generated at the start of the process independently of the data stream. The prediction set is then evaluated at the current covariate $X_t$.

In the i.i.d.\ setting where $\{(X_t,Y_t)\}_{t\geq 1}$ are generated in an i.i.d.~fashion, we further assume that the induced scores $\{s(X_t,Y_t)\}$ are i.i.d.~with a continuous cumulative distribution function (CDF) $\F(\cdot)$.

\paragraph{Metrics and notation.}
We now introduce several key metrics and the notation needed to define them.
\begin{itemize}
    \item {\em Target miscoverage rate.} Let $\alpha\in(0,1)$ denote the target miscoverage rate, which we assume is fixed independently of $T$.

    \item {\em Information available before each time instance.}
For each time instance $t$, let $\mathcal F_{t-1}=\sigma(U,(X_j,Y_j)_{1\le j<t})$ denote the information available before observing $(X_t,Y_t)$; more precisely, this includes all observations available before time $t$ and any internal randomization (i.e., randomness generated by a randomized algorithm itself during execution) used to construct the prediction interval for that time instance.

    \item {\em Prediction intervals and coverage metrics.} At each time instance $t$, the algorithm constructs a prediction interval $\mathcal C_t(\cdot)$ based on the covariate $X_t$. Define the instantaneous miscoverage indicator by
\begin{subequations}
\label{eq:definitions}
    \begin{align}
        e_t \coloneqq \ind\{ Y_t \notin \mathcal{C}_t(X_t)\}=\ind\{s(X_t,Y_t)>q_t\},
    \end{align}
    where the second identity arises from~\eqref{eq:Ct-x-form}. 
   The training-conditional miscoverage probability at time $t$ (see~\eqref{eq:defn-intro-training-cond-cvg}) is formally defined as
    \begin{equation}
\text{(training-conditional)}\qquad \tccvg(t) \coloneqq \P(e_t=1\mid\mathcal F_{t-1}),
\label{eq:defn-tc-miscvg-general}
    \end{equation}
    where the conditional probability is taken w.r.t.~the randomness of the newly arriving sample $(X_t,Y_t)$. In particular, in the i.i.d.~setting, one has $$\tccvg(t)=1-\F(q_t).$$
    In contrast, the long-term coverage error through time $t\geq 1$ is defined as (see~\eqref{eq:defn-intro-long-term-cvg})
    \begin{equation}
\text{(long-term)}\qquad 
\ltcvg(t) \coloneqq \frac{1}{t} \big|\cvgerr(1,t)\big|,
\end{equation}
where $\cvgerr(1,t)$ tracks the cumulative coverage error:
\begin{equation}
\cvgerr(1,t)
\coloneqq \sum_{\tau=1}^{t}(\alpha-e_\tau)
\label{eq:defn-cvg-err-T}
\end{equation}
with the convention that $\cvgerr(1,0)=0$. A positive (resp.~negative) value of $\cvgerr(1,T)$ indicates over-coverage (resp.~under-coverage). 
\end{subequations}

\end{itemize}

\paragraph{Two objectives: long-term vs.~training-conditional coverage.}
As alluded to previously, the current paper considers two natural, yet distinct, notions of coverage control. In order to characterize the fundamental tradeoff between them, we formalize each objective in terms of its target convergence rate and then examine which pairs of rates are jointly achievable. 

\begin{itemize}

\item {\em Objective 1: long-term coverage.}
Consider any fixed exponent $\alt\in [0,1]$.
An algorithm is said to achieve long-term coverage with rate $O(T^{-\alt})$ if there exists a universal constant $\Clt>0$ such that, for every data stream,
\begin{equation}
\ltcvg(T)\le \Clt T^{-\alt}
\qquad\text{ for all  }T\ge1.
\label{eq:ltc-objective}
\end{equation}
For randomized algorithms, this condition~\eqref{eq:ltc-objective} is required to hold simultaneously for all $T\ge 1$ with probability one. In a nutshell, this notion of long-term coverage imposes a pathwise requirement that needs to hold uniformly over all data streams, including adversarial ones.

\item {\em Objective 2: training-conditional coverage.}
Suppose the data stream is generated by a suitable stochastic model (e.g., an i.i.d.~data model),  and fix an exponent $\atc\in [0, 1]$. An algorithm is said to achieve training-conditional coverage at rate $O(T^{-\atc})$ if there exists a universal constant $\Ctc>0$ such that
\begin{equation}
\sqrt{\E\bigl[\big(\tccvg(T)-\alpha\big)^2\bigr]}\le \Ctc T^{-\atc}
\qquad\text{for all sufficiently large }T.
\label{eq:mse-objective}
\end{equation}
Here, the outer expectation in~\eqref{eq:mse-objective} is taken over the randomness of the training history $\mathcal{F}_{T-1}$ (i.e., past samples, past decisions, and realized internal randomization).
At a high level, this coverage notion measures how close the conditional instantaneous miscoverage probability is to its target level, $\alpha$, given the training history. Note that the left-hand side of \eqref{eq:mse-objective} is the root mean squared error (RMSE) of the training-conditional coverage; here we use the RMSE rather than the mean squared error (MSE) so that the two objectives measure coverage error on the same scale.  

\end{itemize}
Importantly, controlling $\ltcvg(T)$ --- even uniformly over arbitrary data streams --- does not necessarily control training-conditional coverage. The long-term objective concerns the absolute difference between the average realized miscoverage and its target (see~\eqref{eq:defn-cvg-err-T} and \eqref{eq:defn-intro-long-term-cvg}), where positive and negative deviations can cancel each other. The two objectives are therefore distinct, although control of training-conditional coverage can often yield control of the long-term coverage metric under appropriate stochastic models. The main goal of this paper is to characterize the tradeoff between these two objectives and the rates achievable for each.

%% file: sections/03_main_results.tex
\section{Main results: a fundamental tradeoff}
\label{sec:main-results}

In this section, we establish a sharp characterization of all achievable rate pairs:
\begin{equation}
\label{eq:achievability-region}
\bigl\{(\alt,\atc)\in [0,1]^2: \atc\le 1/2,\ \alt+\atc\le1\bigr\}.
\end{equation}
Note that prior work has shown that $\alt$ can be as large as $1$ (as achieved, e.g., by \ACI with constant stepsizes~\citep{gibbs2021}), while $\atc$ can be as large as $1/2$ \citep{liang2026}. The above characterization of the achievable region unveils that no single algorithm can attain the best of both worlds: once \(\alt>1/2\), further improvements in the long-term coverage rate necessarily come at the cost of a weaker training-conditional coverage rate.

In what follows, we first prove a converse bound in Section~\ref{sec:lower}, showing that no pair outside this region is statistically achievable by a single algorithm. We then design an algorithm in Section~\ref{sec:upper} that provably attains every exponent pair in the region \eqref{eq:achievability-region}. Throughout, we assume that the prediction set $\mathcal{C}_t(\cdot)$ has the form given in \eqref{eq:Ct-x-form}, and adopt the notation
\begin{equation}
s_t=s(X_t,Y_t),\qquad
e_t=\ind\{s_t>q_t\}.
\label{eq:defn-st-et}
\end{equation}
The threshold $q_t$ is chosen using data observed before time $t$, and the score $s_t$ is evaluated once $Y_t$ is revealed.

\input{sections/03_lower_bound}

\input{sections/04_upper_bound}

\input{sections/04_hard_truncation}

%% file: sections/03_lower_bound.tex
\subsection{Converse bound}
\label{sec:lower}

We now develop a converse bound showing that, in general, no exponent pair lying outside the region in \eqref{eq:achievability-region} is statistically feasible.
We do so by separately ruling out the following two (overlapping) regions:
\begin{align*}
    \mathrm{(i)}&~~ \alt+ \atc > 1 \text{ and } \alt > 1/2; \\  
    \mathrm{(ii)}&~~ \atc > 1/2. 
\end{align*}
Taken together, these two regions cover the complement of \eqref{eq:achievability-region}; see also Figure~\ref{fig:coverage-tradeoff}. We state the formal converse result in the following theorem.

\begin{theorem}
\label{thm:lower}
Fix any $\alpha \in (0,1)$. 
Suppose that a non-anticipating algorithm simultaneously achieves \eqref{eq:ltc-objective} for arbitrary data streams and \eqref{eq:mse-objective} for i.i.d.~data models. 
\begin{itemize}
\item[(i)] If $\alt > 1/2$, then one necessarily has $\alt+\atc\leq 1$;

\item[(ii)] If each prediction set $\mathcal{C}_t(x)$ ($x\in \mathcal{X}$) is a union of at most $K$ intervals, for some fixed $K>0$, then there exists an i.i.d.\ model under which one has $\atc\leq 1/2$.

\end{itemize}

\end{theorem}

    As will be seen from the analysis, Part (i) of Theorem~\ref{thm:lower} applies to any algorithm and data stream model satisfying the assumptions in Section~\ref{sec:setup}, while Part (ii) has a minimax flavor, i.e., for each algorithm satisfying the (commonly satisfied) interval assumption, there exists an i.i.d.\ model under which the training-conditional rate exponent cannot exceed $1/2$.

%% file: sections/04_upper_bound.tex
\begin{algorithm}[t]
\DontPrintSemicolon
\caption{\textsc{Barrier-adjusted Conformal Prediction} (\CBIC)}
\label{alg:barrier}
\textbf{input:} 
target miscoverage level $\alpha$,  long-term coverage rate exponent $\alt$,  constants $c\ge1$ and $c_{\eta}\ge1$.\;
\textbf{initialize:} $\cvgerr(1,0)\gets0$.\;
\For{$t=1,2,\ldots$}{
    compute $q_t\gets\mathsf{quantile}_t\Big(1-\alpha-\cvgerr(1,t-1)\eta_t\big(\cvgerr(1,t-1)\big)\Big)$, where $\mathsf{quantile}_t(\cdot)$ and $\eta_t(\cdot)$ are defined in \eqref{eq:quantile-map} and \eqref{eq:gain}, respectively. 
\tcp*{update quantile estimate.}
    observe $X_t$; construct $\mathcal{C}_t(X_t)=\{y:s(X_t,y)\le q_t\}$. \tcp*{form prediction set.}
    observe $Y_t$; compute $s_t\gets s(X_t,Y_t)$.\tcp*{compute induced score.} $\cvgerr(1,t)\gets\cvgerr(1,t-1)+\alpha-\ind\{s_t>q_t\}$.
    \tcp*{cumulative coverage error.}
}
\end{algorithm}

\subsection{Algorithm and coverage guarantees}
\label{sec:upper}

Next, we put forward an algorithm that provably attains every rate-exponent pair in the region~\eqref{eq:achievability-region}. 

\begin{figure}[t]
\centering
\includegraphics[width=.75\linewidth]{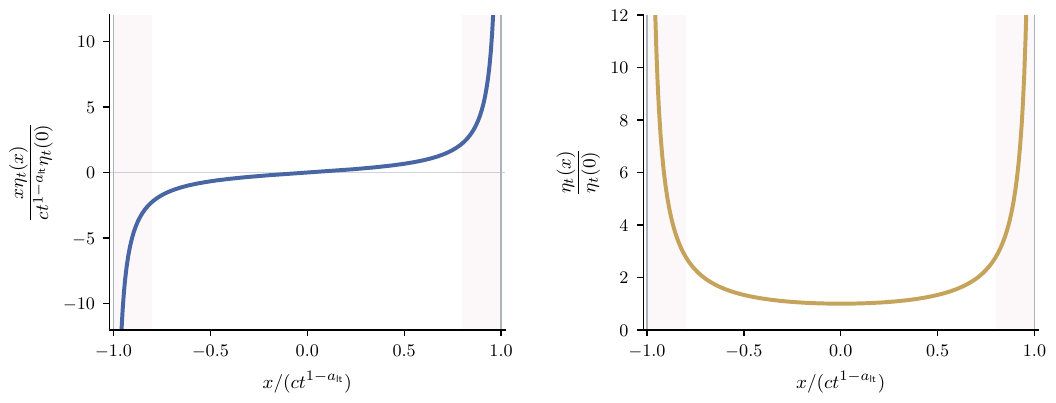}
\caption{Illustration of properties of the barrier function $\eta_t(\cdot)$ in \eqref{eq:gain}. Both $x\eta_t(x)$ and $\eta_t(x)$ become unbounded as $|x|/(ct^{1-\alt})$ approaches 1. }
\label{fig:barrier}
\end{figure}

\paragraph{Proposed algorithm: \CBIC.}
At each time $t$, rather than directly using the empirical $(1-\alpha)$-quantile
of the previously observed scores, we propose to adjust the nominal empirical quantile level based on the cumulative coverage error. More concretely, we propose the following update:
\begin{equation}
q_t=\mathsf{quantile}_t\Big(
1-\alpha-r_t\big(\cvgerr(1,t-1)\big)
\Big),
\label{eq:pid-integral}
\end{equation}
where $\mathsf{quantile}_t(\cdot)$ is an empirical quantile
function and $r_t(\cdot)$ maps the accumulated coverage
error to an adjustment of the nominal coverage level. We next specify these two functions.
\begin{itemize}
    \item \emph{Empirical quantile function $\mathsf{quantile}_t(\cdot)$.}
    Recall that $s_{t}=s(X_t,Y_t)$. At time $t$, we form the augmented score multiset
    \begin{align}
        \mathcal{S}_t \coloneqq \{s_1,\ldots,s_{t-1},+\infty\},
    \end{align}
    retaining tied scores with their multiplicities, and define, for any level $v\in \mathbb{R}$,  
\begin{equation}
\mathsf{quantile}_t(v) \coloneqq 
\begin{cases}
    -\infty, & v\le0,\\
    \lceil tv\rceil\text{-th smallest element in }\mathcal{S}_t, & 0<v<1,\\
    +\infty, & v\ge1.
\end{cases}
\label{eq:quantile-map}
\end{equation}
%

    \item \emph{Quantile-level corrector $r_t(\cdot)$.}
    To achieve the prescribed long-term coverage bound $\ltcvg(t)\le ct^{-\alt}$,
we choose both $r_t(\cdot)$ and $\eta_t(\cdot)$ as functions of the exponent $\alt$. Specifically, we set
    \begin{equation}
        r_t(x)=x\eta_t(x),
        \label{eq:choice-rt-func}
    \end{equation}
    where $\eta_t(\cdot)$ is a barrier function at $|x|=ct^{1-\alt}$ given by
\begin{equation}
\eta_t(x)=
\begin{cases}
\displaystyle c_{\eta}\underbrace{\frac{1}{c^2t^{2(1-\alt)}}}_{\text{scale}}
\underbrace{\frac{1}{1-(x/(ct^{1-\alt}))^2}}_{\text{barrier}},
& |x|<ct^{1-\alt},\\[1ex]
+\infty, & |x|=ct^{1-\alt},
\end{cases}
\label{eq:gain}
\end{equation}
for some fixed constants $c\ge1$ and $c_{\eta}\ge1$. At the boundary, we use $\mathsf{quantile}_t(\pm\infty)=\pm\infty$.
Here, the corrector $r_t(\cdot)$ is designed to counteract both undercoverage
and overcoverage. As $|x|$ approaches the boundary $ct^{1-\alt}$
(which is aligned with the prescribed long-term coverage requirement), the barrier
function $\eta_t(x)$ amplifies the degree of adjustment to the quantile level.
See Figure~\ref{fig:barrier} for an illustration.
\end{itemize}
\noindent
Substituting~\eqref{eq:choice-rt-func} into~\eqref{eq:pid-integral} leads to our proposed procedure:
\begin{equation}
q_t=\mathsf{quantile}_t\Big(1-\alpha-\cvgerr(1,t-1)\eta_t\bigl(\cvgerr(1,t-1)\bigr)\Big).
\label{eq:algorithm}
\end{equation}
More broadly, this \CBIC update can be viewed as a special case of the conformal PID control framework
\citep{angelopoulos2023}: it uses the cumulative coverage error as an
integral term to adjust the nominal quantile level with the aid of a barrier function.
Throughout this work, we call this method \emph{Barrier-adjusted Conformal Prediction} (\CBIC) and summarize it in Algorithm~\ref{alg:barrier}.

\paragraph{Theoretical guarantees for \CBIC.}
We are now positioned to present the coverage guarantees for \CBIC. We first establish that \CBIC provably achieves the long-term coverage objective~\eqref{eq:ltc-objective} simultaneously for every time instance, without imposing any assumption on the data stream.

\begin{theorem}[long-term coverage]
\label{prop:buffer}
For any fixed $\alt \in [0,1]$ and any $c\ge1$ and $c_{\eta}\ge1$ in \eqref{eq:gain}, Algorithm~\ref{alg:barrier} achieves
\begin{equation}
\ltcvg(t)=\frac{|\cvgerr(1,t)|}{t}\le ct^{-\alt},
\qquad\text{for all }t\ge1
\label{eq:buffer}
\end{equation}
for any data stream and scores. 
\end{theorem}

Next, we establish a training-conditional coverage guarantee  under the i.i.d.\ model in Section~\ref{sec:setup}.
\begin{theorem}[training-conditional coverage]
\label{thm:upper}
Suppose the pairs $\{(X_t,Y_t)\}_{t\geq 1}$ are i.i.d.\ and the induced score $s_t=s(X_t,Y_t)$ has a continuous CDF $\F(\cdot)$. For $c\ge1$ and $c_{\eta}\ge1$ in \eqref{eq:gain},  Algorithm~\ref{alg:barrier} achieves
\begin{equation}
\sqrt{\E\bigl[(\tccvg(t)-\alpha)^2\bigr]}
\le C\bigl(t^{-1/2}+t^{-(1-\alt)}\bigr),\qquad t\ge1,
\label{eq:upper-mse}
\end{equation}
where $C>0$ depends only on $\alpha,\alt,c$ and $c_{\eta}$.
\end{theorem}

Taken together with the converse bound in Theorem~\ref{thm:lower}, these results characterize sharply the optimal tradeoff between long-term and training-conditional coverage achievable by a single algorithm. For any prescribed long-term exponent $\alt$, Theorem~\ref{prop:buffer} guarantees the long-term coverage rate in~\eqref{eq:ltc-objective} for arbitrary data streams, while Theorem~\ref{thm:upper} ensures that \CBIC achieves any rate exponent $\atc$ satisfying
\begin{equation}
\atc\leq\min\left\{\frac12,\,1-\alt\right\},  
\end{equation}
and hence every rate-exponent pair in the achievable region~\eqref{eq:achievability-region}.

%% file: sections/04_hard_truncation.tex
\subsection{Comparisons with prior and concurrent work}
\label{subsec:loss-comparison}

\paragraph{Comparison with \ACI.} 
We first compare the coverage guarantees of \CBIC with those of \ACI, a widely studied method for controlling long-term coverage \citep{gibbs2021}. More concretely, \ACI adopts the following threshold update: 
\begin{equation}
q_1^{\ACI}=1,\qquad q_{t+1}^{\ACI}=q_t^{\ACI}+\eta_t(e_t-\alpha),\qquad t\geq 1,
\label{eq:ACI-experiment}
\end{equation}
where $\eta_t\geq 0$ denotes the stepsize at time $t$. With a decaying stepsize $\eta_t$ on the order of $t^{-(1-\alt)}$, \citet{angelopoulos2024} proved that \ACI achieves a long-term coverage rate of $O(T^{-\alt})$.
For i.i.d.\ pairs $(X_t,Y_t)$ with bounded scores whose density is bounded above and bounded
away from zero near the target quantile, adapting the proof of
\citet[Proposition~2]{angelopoulos2024} readily yields the following
bound on the square root of the time-averaged training-conditional MSE:
\[
\left(
\frac{1}{T}\sum_{t=1}^{T}
\E\Bigl[\big(\tccvg(t)-\alpha\big)^2\Bigr]
\right)^{1/2}
=
O\big(T^{-(1-\alt)/2}\big).
\]
For $1/2<\alt<1$ and $\eta_t=\eta_0 t^{-(1-\alt)}$ with $\eta_0>0$,  the analyses of \citet[Lemmas~F.4 and~F.7]{gui2026} readily imply a matching lower bound for scores uniformly distributed on $[0,1]$.
Importantly, this rate is strictly slower than the $O\big(T^{-(1-\alt)}\big)$ rate
established for \CBIC.

\paragraph{Comparison with concurrent work by \citet{gui2026}.}
We next compare our results with the concurrent work of \citet{gui2026}, which
also studied the tradeoff between long-term coverage on arbitrary data
streams and training-conditional coverage under  i.i.d.\ settings. Note that \citet{gui2026}  measured training-conditional performance by the expected
cumulative disagreement with a coverage oracle, namely,
\begin{align}
\sum_{t=1}^{T}
\E\Bigl[
\bigl|
\ind\{Y_t\notin\mathcal C_t(X_t)\}
-
\ind\{Y_t\notin\mathcal C_t^\star(X_t)\}
\bigr|
\Bigr],
\end{align}
where $\mathcal C_t^\star(\cdot)$ stands for a coverage oracle satisfying
$\P\left(
Y_t\notin\mathcal C_t^\star(X_t)
\,\middle|\,\mathcal F_{t-1}
\right)
=\alpha
.$
Clearly, this differs from the RMSE criterion,  $\sqrt{\E\bigl[\big(\tccvg(T)-\alpha\big)^2\bigr]}$, considered herein.   
For a prescribed long-term coverage rate of $O(t^{-\alt})$, they
proposed a hard-truncation procedure and established its optimal
expected disagreement rate under this constraint. The procedure's
threshold in \citet[Eq.~(18)]{gui2026} is given by
\begin{equation}
q_t^{\HT}=
\begin{cases}
+\infty,&-\cvgerr(1,t-1)+1-\alpha>ct^{1-\alt},\\
-\infty,&-\cvgerr(1,t-1)-\alpha<-ct^{1-\alt},\\
\mathsf{quantile}_t(1-\alpha),&\text{otherwise},
\end{cases}
\label{eq:hard-truncation}
\end{equation}
where $c\ge1/2$ is some numerical constant, and $\cvgerr(1,t-1)$ is the corresponding cumulative coverage
error generated by this procedure (as defined in \eqref{eq:defn-cvg-err-T}).

In view of the difference in the training-conditional coverage metrics, we compare the methods in two ways. First, we show that \CBIC attains the optimal expected cumulative disagreement rate established by \citet{gui2026}. Second, we derive an RMSE lower bound showing that their hard-truncation procedure is suboptimal under our RMSE metric.

\begin{itemize}
\item {\em Optimality of \CBIC for expected cumulative disagreement.}
Suppose the pairs $(X_t,Y_t)$ are i.i.d.\ and the induced score $s_t$ has a continuous CDF $\F(\cdot)$. Let $q^\star$ indicate the population $(1-\alpha)$-quantile and take $\mathcal C_t^\star(x)=\{y:s(x,y)\le q^\star\}$. Recognizing that
\[
\P\!\left(
\ind\{s_t\le q_t\}\ne\ind\{s_t\le q^\star\}
\,\middle|\,\mathcal F_{t-1}
\right)
=
\bigl|\F(q_t)-\F(q^\star)\bigr|=\bigl|\tccvg(t)-\alpha\bigr|,
\]
we have
\begin{align}
\sum_{t=1}^{T}
\E\Bigl[
\bigl|
\ind\{Y_t\notin\mathcal C_t(X_t)\}
-
\ind\{Y_t\notin\mathcal C_t^\star(X_t)\}
\bigr|
\Bigr] &= \sum_{t=1}^{T}\P\big(
\ind\{s_t\le q_t\}\ne\ind\{s_t\le q^\star\}\big) \notag\\
&=
\sum_{t=1}^{T}\E\bigl[|\tccvg(t)-\alpha|\bigr].
\label{eq:disagreement}
\end{align}
Thus, in this setting, expected cumulative disagreement equals the
cumulative $\ell_1$ training-conditional coverage error. Our RMSE criterion,
in contrast, measures the square root of the second moment of this
error at each time.

Fix any $1/2<\alt<1$ and suppose the long-term coverage requirement
$\ltcvg(t)\le O(t^{-\alt})$ holds. Theorem~\ref{thm:upper} and
Cauchy-Schwarz give
\[
\sum_{t=1}^{T}\E\bigl[|\tccvg(t)-\alpha|\bigr]
\le\sum_{t=1}^{T}\sqrt{\E\bigl[(\tccvg(t)-\alpha)^2\bigr]}
=O(T^{\alt}),
\]
which matches the lower bound of \citet[Theorem~A.1]{gui2026}. Hence, \CBIC attains the optimal rate
under their cumulative disagreement metric, while also achieving the optimal
RMSE rate established in Section~\ref{sec:upper}.

\item {\em Suboptimality of hard truncation under the RMSE criterion.}
Although the hard-truncation procedure attains the optimal rate for
expected cumulative disagreement, the following theorem shows that it
is suboptimal under the RMSE metric $\sqrt{\E\bigl[\big(\tccvg(T)-\alpha\big)^2\bigr]}$.

\begin{theorem}
\label{prop:ht-mse-lower}
Fix $\alpha\in(0,1)$, $1/2<\alt<1$, and $c\ge1/2$. Suppose the pairs $(X_t,Y_t)$ are i.i.d.\ and the induced score $s_t$ has a continuous CDF $\F(\cdot)$. Apply the hard-truncation algorithm \eqref{eq:hard-truncation}, and write $\tccvg^{\HT}(t)$ for its training-conditional miscoverage probability (as in the definition~\eqref{eq:definitions}). There exists a universal constant $C_2>0$ such that, for all sufficiently large $T$,
\begin{equation}
\left(\frac1T\sum_{t=1}^{T}\E\Bigl[(\tccvg^{\HT}(t)-\alpha)^2\Bigr]\right)^{1/2}
\geq C_2 T^{-(1-\alt)/2}.
\label{eq:ht-mse-lower}
\end{equation}
\end{theorem}
The proof is postponed to Section~\ref{app:ht-mse}.
By comparison, \CBIC achieves the pointwise RMSE bound $\sqrt{\E\bigl[(\tccvg(t)-\alpha)^2\bigr]}=O(t^{-(1-\alt)})$ and hence a root time-averaged MSE of $O(T^{-(1-\alt)})$, which strictly outperforms the lower-bound rate $T^{-(1-\alt)/2}$ in~\eqref{eq:ht-mse-lower}.
This gap arises from the different ways the methods enforce long-term
coverage.  
Hard truncation leaves the nominal quantile unchanged until the cumulative error reaches a point at which a full or empty prediction set is needed to maintain the prescribed long-term coverage constraint; each such set incurs a constant squared training-conditional error. In contrast, \CBIC adjusts the quantile level proactively as the cumulative error grows, even when no adjustment is needed to satisfy the long-term coverage requirement at that time, thereby reducing the need for extreme prediction sets.

\end{itemize}

%% file: sections/05_experiments.tex
\section{Numerical experiments}
\label{sec:experiments}

This section evaluates the empirical coverage performance of \CBIC and compares it with that of several alternative methods. Our experiments use $1{,}000$ independent score streams, each consisting of $T=500{,}000$ i.i.d.\ draws from $\mathsf{Unif}(0,1)$. We set the target miscoverage level to $\alpha=0.1$ and consider $\alt\in\{0.5,0.75,0.9\}$. For \CBIC, we set $c=c_{\eta}=16$ in \eqref{eq:gain}, which satisfies the conditions of Theorems~\ref{prop:buffer} and~\ref{thm:upper}.
All methods are evaluated on the same data streams\footnote{Code for reproducing all results is available at
\url{https://github.com/faketomatoes/BarrierCP}.}.

\subsection{Baseline methods and evaluation protocol}

We compare \CBIC numerically with the following three baseline methods:
\begin{enumerate}
\item \textit{Unadjusted conformal prediction (CP).} This method uses the unadjusted quantile as the threshold, i.e., 
\begin{equation}
q_t=\mathsf{quantile}_t(1-\alpha),\qquad t\geq 1.
\label{eq:algorithm-numerics}
\end{equation}
This is a special case of \eqref{eq:pid-integral} with $r_t\equiv 0$.

\item \textit{Hard truncation.} This method \citep{gui2026} corresponds to the rule in \eqref{eq:hard-truncation} with coefficient $c=16$, where its cumulative error is computed from its own predictions. 

\item \textit{\ACI.} This method \citep{gibbs2021,angelopoulos2024} applies the update rule \eqref{eq:ACI-experiment},
where we consider both constant stepsizes and decaying stepsizes: 
\begin{align}
\eta_t=\begin{cases}
1/15,&\text{constant stepsizes},\\
t^{-(1-\alt)}/15,&\text{decaying stepsizes}.
\end{cases}
\end{align}
The threshold is updated after observing the score at time $t$. Both stepsize schedules and the initialization are fixed. We also examine in Appendix~\ref{app:aci-ablation} the sensitivity to the stepsize coefficient.
\end{enumerate}
All methods cover the first score almost surely. We initialize \ACI with \(q_1=1\) and the remaining methods with \(q_1=+\infty\).

Recall that we generate $1{,}000$ independent score streams, which we index by $r\in\{1,\ldots,1000\}$. For the $r$-th stream, let $q_{r,t}$ and $e_{r,t}$ denote the threshold and miscoverage indicator at time $t$, respectively (analogous to $q_t$ and $e_t$ in \eqref{eq:definitions}). Since the score \(s_{r,t}\) at time \(t\) in stream \(r\) --- defined analogously to \eqref{eq:defn-st-et} --- obeys
$s_{r,t}\sim\mathsf{Unif}(0,1)$ and is independent from the scores observed before time $t$, the training-conditional miscoverage probability $\tccvg_r(t)$ for the $r$-th stream --- defined analogously to~\eqref{eq:defn-tc-miscvg-general} --- is given by
\[
\tccvg_r(t)
=\P(s_{r,t}>q_{r,t}\mid\mathcal F_{t-1})
=1-\clip(q_{r,t},0,1),
\]
where $\clip(x,0,1)\coloneqq \min\{1,\max\{0,x\}\}$ projects $x$ to the interval $[0,1]$.  
Thus, we compute the squared training-conditional coverage error $(\tccvg_r(t)-\alpha)^2$ exactly at each time, and estimate its expectation over training histories by averaging across results over the $1{,}000$ streams. For the long-term coverage comparison, we report the largest absolute cumulative coverage error over all streams and all prefixes, normalized by the final horizon, i.e., 
\begin{equation}
\frac1T\max_{1\le r\le1000}\max_{1\le s\le T}
\Bigg|\sum_{j=1}^{s}(\alpha-e_{r,j})\Bigg|
=\max_{1\le r\le1000}\max_{1\le s\le T}\frac{s}{T}\ltcvg_r(s),
\label{eq:empirical-maximum}
\end{equation}
which we call the \emph{LTC error}, short for long-term coverage error.  Here, $\ltcvg_r(s)$ is the long-term coverage error through time $s$ in the $r$-th stream, as defined in Section~\ref{sec:setup}. For \CBIC, Theorem~\ref{prop:buffer} gives $\ltcvg_r(s)\le cs^{-\alt}$ for every stream and time $s$, so the LTC error in~\eqref{eq:empirical-maximum} is at most $cT^{-\alt}$.

We evaluate training-conditional coverage using the time-average training-conditional MSE, i.e., 
\begin{equation}
\frac{1}{1000T}\sum_{r=1}^{1000}\sum_{t=1}^{T}
\bigl(\tccvg_r(t)-\alpha\bigr)^2.
\label{eq:empirical-mse}
\end{equation}
At the final horizon $T=500{,}000$, Table~\ref{tab:main-results} (to be described shortly) reports the \emph{Overall MSE} 
averaged over time $1$ through time $T$ (defined as \eqref{eq:empirical-mse}), and the \emph{Late-stage MSE},
\[
\frac{1}{1000(T/2)}\sum_{r=1}^{1000}\sum_{t=T/2+1}^{T}
\bigl(\tccvg_r(t)-\alpha\bigr)^2,
\]
which averages over times $t=250{,}001,\ldots,500{,}000$. Both metrics are also averaged over the $1{,}000$ streams. 
Additional numerical results are provided in
Appendix~\ref{app:diagnostics}.

\begin{figure}[!htb]
\centering
\includegraphics[width=\linewidth]{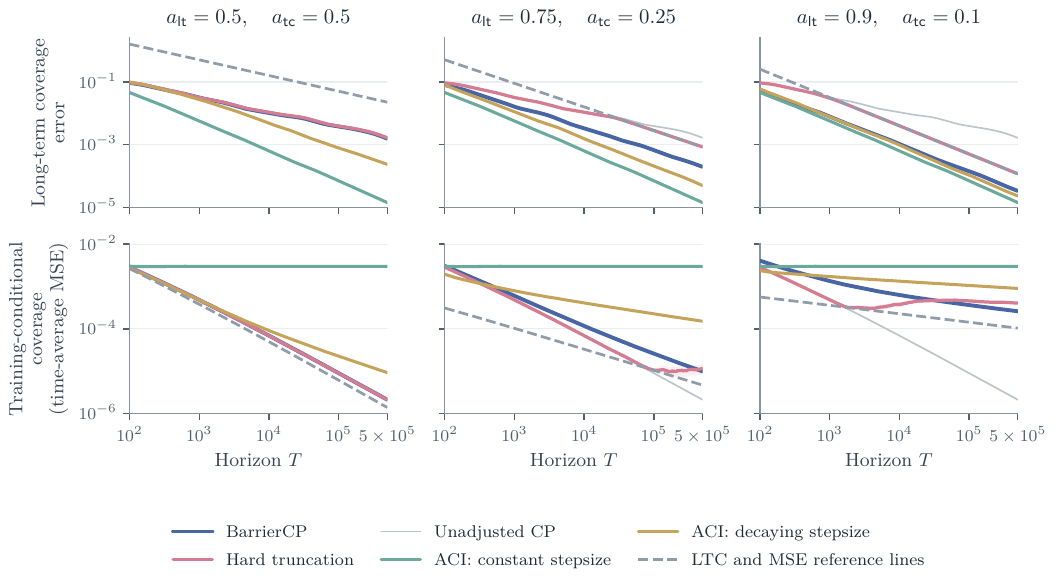}
\caption{Long-term coverage error and training-conditional MSE over time
for i.i.d.\ score streams. All methods are evaluated on the same
$1{,}000$ streams.  Each column uses $\atc=\min\{1/2,1-\alt\}$. Top: LTC error \eqref{eq:empirical-maximum} and the LTC requirement $16T^{-\alt}$. For visualization, LTC error curves are
smoothed in log--log coordinates using a local-linear Gaussian kernel
with bandwidth $0.12$ decades; endpoint values are preserved. Bottom: time-average training-conditional MSE \eqref{eq:empirical-mse}, with pointwise $95\%$ Monte Carlo intervals. The dashed MSE reference line is proportional to
$T^{-1}\sum_{t=1}^T t^{-2\atc}$. In each column, we choose the largest coefficient
that keeps this line at or below the empirical MSE curves of all methods
satisfying the LTC requirement at every plotted horizon.
\CBIC and hard truncation use $c=16$. \ACI uses \eqref{eq:ACI-experiment}; its decaying stepsize matches the LTC rate in each column, while its constant stepsize gives an $O(T^{-1})$ LTC bound with coefficient $16$. Curves are plotted for $T\ge100$, but all time averages include
observations from $t=1$.}
\label{fig:main-experiment}
\end{figure}

\subsection{Empirical performance}

We now examine numerically how the aforementioned methods balance long-term coverage against training-conditional coverage across the three values of $\alt\in\{0.5,0.75,0.9\}$. Figure~\ref{fig:main-experiment} compares their long-term coverage errors and time-average training-conditional MSEs. At $\alt=0.5$, unadjusted CP remains within the prescribed LTC requirement over the displayed horizons, and its training-conditional MSE is closely matched by those of hard truncation and \CBIC. At $\alt=0.75$ and $0.9$, unadjusted CP exceeds the prescribed LTC requirement, with the excess appearing earlier and becoming more evident as $\alt$ increases. This illustrates that low training-conditional MSE alone does not ensure that a method meets a more stringent LTC requirement.

Hard truncation uses the nominal empirical quantile when both possible updates
keep the cumulative error within the permitted range; otherwise, it
selects a threshold corresponding to training-conditional miscoverage $0$ or $1$.
These choices incur squared errors of $\alpha^2$ or $(1-\alpha)^2$,
respectively, and become more frequent as the LTC requirement tightens,
increasing the training-conditional MSE. By contrast, \CBIC adjusts the quantile
level more strongly as the cumulative error approaches the boundary.
This gradual correction reduces the need for such extreme thresholds
and yields lower training-conditional MSE at the larger horizons for $\alt=0.75$ and $0.9$.

\begin{table}[!htbp]
\centering\small
\setlength{\tabcolsep}{5pt}
\begin{tabular*}{\linewidth}{@{\extracolsep{\fill}}clrrrr@{}}
\toprule
$\alt$ & Method & LTC error & Overall MSE & Late-stage MSE & Full/empty count\\
\midrule
0.5 & Hard truncation & $1.657\!\times\!10^{-3}$ & $\boldsymbol{2.119\!\times\!10^{-6}}$ & $\boldsymbol{2.684\!\times\!10^{-7}}$ & 0\\
    & \CBIC & $1.567\!\times\!10^{-3}$ & $2.125\!\times\!10^{-6}$ & $2.688\!\times\!10^{-7}$ & 0\\
    & \ACI (constant stepsize) & $\boldsymbol{1.440\!\times\!10^{-5}}$ & $2.968\!\times\!10^{-3}$ & $2.970\!\times\!10^{-3}$ & ---\\
    & \ACI (decaying stepsize) & $2.380\!\times\!10^{-4}$ & $9.281\!\times\!10^{-6}$ & $5.053\!\times\!10^{-6}$ & ---\\
\addlinespace[3pt]
0.75 & Hard truncation & $8.508\!\times\!10^{-4}$ & $1.171\!\times\!10^{-5}$ & $1.285\!\times\!10^{-5}$ & $63.717$\\
     & \CBIC & $1.980\!\times\!10^{-4}$ & $\boldsymbol{9.924\!\times\!10^{-6}}$ & $\boldsymbol{4.970\!\times\!10^{-6}}$ & 0\\
    & \ACI (constant stepsize) & $\boldsymbol{1.440\!\times\!10^{-5}}$ & $2.968\!\times\!10^{-3}$ & $2.970\!\times\!10^{-3}$ & ---\\
    & \ACI (decaying stepsize) & $5.020\!\times\!10^{-5}$ & $1.509\!\times\!10^{-4}$ & $1.223\!\times\!10^{-4}$ & ---\\
\addlinespace[3pt]
0.9 & Hard truncation & $1.188\!\times\!10^{-4}$ & $4.064\!\times\!10^{-4}$ & $3.910\!\times\!10^{-4}$ & $2{,}334.707$\\
    & \CBIC & $3.380\!\times\!10^{-5}$ & $\boldsymbol{2.594\!\times\!10^{-4}}$ & $\boldsymbol{2.198\!\times\!10^{-4}}$ & $0.023$\\
    & \ACI (constant stepsize) & $\boldsymbol{1.440\!\times\!10^{-5}}$ & $2.968\!\times\!10^{-3}$ & $2.970\!\times\!10^{-3}$ & ---\\
    & \ACI (decaying stepsize) & $2.340\!\times\!10^{-5}$ & $8.977\!\times\!10^{-4}$ & $8.342\!\times\!10^{-4}$ & ---\\
\bottomrule
\end{tabular*}
\caption{Long-term coverage error and training-conditional MSE at $T=500{,}000$, estimated using the same $1{,}000$ score streams for all methods. Boldface marks the smallest value in each error column within each $\alt$ group. Full/empty count is the mean number of times per
stream that the method selects a threshold yielding either the
full or the empty prediction set. It excludes infinite thresholds arising solely from quantile rounding. Dashes indicate that this count is not applicable to \ACI.}
\label{tab:main-results}
\end{table}

The LTC error reported in Table~\ref{tab:main-results} is the largest absolute cumulative coverage error across all streams and time prefixes, normalized by the horizon:
\[
\frac1T\max_{1\le r\le1000}\max_{1\le s\le T}
\Bigg|\sum_{j=1}^{s}(\alpha-e_{r,j})\Bigg|,
\qquad T=500{,}000.
\]
For the full/empty count in Table~\ref{tab:main-results}, we count
the times hard truncation uses either of the first two cases in
\eqref{eq:hard-truncation}, and the times the adjusted quantile level
in~\eqref{eq:algorithm} falls outside $(0,1)$ for \CBIC. At
$\alt=0.9$, hard truncation selects a threshold yielding a full or empty
prediction set an average of about $2{,}335$ times per stream, compared
with $0.023$ times for \CBIC. At $\alt=0.75$, \CBIC selects such a
threshold zero times in the simulation, whereas hard truncation does so
in $138$ of the $1{,}000$ streams. These results suggest that \CBIC
maintains coverage primarily by adjusting the quantile level.

Among the methods in Table~\ref{tab:main-results}, hard truncation has the lowest Overall and Late-stage MSE at \(\alt=0.5\), though its values are nearly identical to those of \CBIC. At \(\alt=0.75\) and \(0.9\), \CBIC has the lowest values for both metrics. The gap widens over time: as the LTC requirement tightens, hard truncation increasingly selects thresholds corresponding to full or empty prediction sets, which raises its training-conditional MSE and contributes to its higher error at the final horizon.

\ACI with a constant stepsize achieves the smallest empirical LTC error, but has relatively high training-conditional MSE. Using a decaying stepsize in \ACI lowers the MSE, though it remains above \CBIC{}'s at the later horizons shown. Appendix~\ref{app:diagnostics} presents the local-MSE curves and stepsize ablation.

\FloatBarrier

%% file: sections/04_related_work.tex
\section{Related work}
\label{sec:related}

Conformal prediction was initially developed under exchangeability \citep{vovk2005algorithmic,shafer2008,lei2018distribution}, and
subsequent work extended it to settings with non-exchangeability and distribution shift
\citep{barber2023,tibshirani2019conformal,podkopaev2021distribution,ai2024not,oliveira2024split,barber2025predictive}.  When it comes to online conformal prediction, 
\citet{gibbs2021} introduced long-term coverage as a criterion and analyzed \ACI under
this criterion. They also studied deviations of miscoverage
probabilities under a stationary hidden Markov model. The \ACI update analyzed in \citet{gibbs2021} used a fixed stepsize. Subsequently, \citet{angelopoulos2024} adopted a decaying stepsize schedule in \ACI that
preserved long-term coverage on arbitrary data streams and enabled
convergence of training-conditional coverage under i.i.d.\ settings. For time-series data, \citet{zaffran2022} analyzed the effect of \ACI's
learning rate in both exchangeable and autoregressive settings. \citet{angelopoulos2023} further generalized \ACI through the framework of conformal PID control,
combining feedback from past cumulative coverage errors with forecasts of future
score quantiles. Relatedly, \citet{angelopoulos2025gradient}
interpreted long-term coverage as gradient equilibrium under quantile
loss and extended this perspective to broader online learning problems.

Another strand of work studied training-conditional coverage, which assesses
coverage conditional on the data used to construct the prediction set.
\citet{vovk2012,bian2023,liang2025algorithmic} established such guarantees for
split conformal and examined whether they extend to other
conformal procedures.  For related criteria, \citet{areces2024limits} derived minimax lower
bounds for estimating weighted conformal coverage and weak calibration
error. Under i.i.d.~online settings, \citet{angelopoulos2024} showed that \ACI with decaying
stepsizes achieves training-conditional convergence when the online
scores converge to a limiting score function; they also
derived quantile mean-squared-error bounds under a local density lower
bound.   \citet{areces2025} established convergence of history-conditional
coverage through online optimization when the conditional error quantiles
are linear in past data.  
\citet{ge2025} provided one-sided training-conditional guarantees  over a fixed horizon for i.i.d.\ data with
semi-bandit feedback. \citet{humbert2025} bounded the realized false coverage proportion
among selected times for arbitrary sequences and the instantaneous
miscoverage probability conditional on selection and history under
stochastic assumptions. More recently, \citet{liang2026} studied training-conditional
cumulative regret under independent data with 
distribution drift, developing adaptive split- and full-conformal
methods with minimax-optimal performance guarantees.

Online conformal prediction and related forecasting methods have also
been studied under performance criteria beyond the above coverage notions. For quantile
loss, \citet{bhatnagar2023} established strongly adaptive regret
guarantees against the best fixed threshold on every time interval, while
\citet{gibbs2024conformal} obtained local regret guarantees for
dynamically tuned \ACI under arbitrary distribution shifts. For multi-level forecasts,
\citet{ding2025multilevel} studied calibration, noncrossing, and
quantile-loss regret, and \citet{liu2026multilevel} showed that
isotonic projection improved the weighted interval score for symmetric
intervals. Other work considered prediction-set efficiency,
group-based and selection-based calibration, and task-specific risk
criteria \citep{srinivas2026,liu2026hardcoverage,gupta2022multivalid,bastani2022practical,ramalingam2025,bao2025cap,feldman2023risk,lekeufack2024}. Conformal prediction methods for dependent time-series data have been developed by, e.g., \citet{chernozhukov2018exact,xu2021conformal,zaffran2022,xu2023SPCI,lin2022CPTD,chen2024conformalized,szabadvary2024adaptive,stocker2025gentle,li2026announced}. More broadly, related work has also used randomized expert review to achieve long-run error control for online conformal annotation under distribution shift \citep{zhang2026conformal}.

%% file: sections/07_discussion.tex
\section{Discussion}
\label{sec:discussion}

In this paper, we have examined the fundamental tradeoff between long-term and training-conditional coverage in online conformal prediction, with guarantees for the former holding on arbitrary data streams and those for the latter established under i.i.d.\ models. Taken together, our converse bound and the coverage guarantees for \CBIC give a sharp characterization of the achievable tradeoff. In particular, when the target long-term coverage exponent obeys $1/2<\alt<1$, our theory rules out any training-conditional coverage exponent \(\atc>1-\alt\), while the proposed \CBIC algorithm provably attains the optimal tradeoff \(\atc=1-\alt\). By contrast, the widely used method \ACI does not attain this boundary. 

An open question is how the tradeoff in~\eqref{eq:achievability-region}
evolves as we progressively relax the assumptions on the data-generating
process, starting from i.i.d.\ sampling and ultimately allowing arbitrary,
potentially adversarial data streams. There are several ways to depart
from the i.i.d.\ model. For instance, \citet{liang2026} allow the data
distribution to vary over time while retaining independence.
Alternatively, one could introduce temporal dependence through
weakly dependent processes or hidden Markov models.

These observations raise three questions.
First, how can we formally characterize a gradual transition between
the i.i.d.\ and adversarial settings?
Second, what performance measure would be appropriate for each
intermediate data-generating mechanism along such a transition?
Associating each of these mechanisms with a corresponding performance
measure would naturally give rise to a multi-objective optimization
problem. Finally, can we characterize the Pareto frontier of the
jointly achievable rates and design algorithms that attain it?



%% file: sections/06_analysis.tex

\section{Proof of the converse bound in Theorem~\ref{thm:lower}}
We prove Parts~(i) and~(ii) separately.

\paragraph{Proof of Part~(i).}
Consider any fixed pair $(\alt,\atc)$  obeying $\alt>1/2$ and $\alt+\atc>1$. For any $t\geq 1$, one can use the definition~\eqref{eq:definitions} to deduce that
\begin{align}
&\E\Bigl[\big(\cvgerr(1,t)\big)^2-\big(\cvgerr(1,t-1)\big)^2\Bigr]\nonumber\\
&\qquad=2\E\Bigl[\cvgerr(1,t-1)\big(\alpha-e_t\big) \Bigr]
       +\E\bigl[(\alpha-e_t)^2\bigr] \nonumber\\
&\qquad=2\E\Bigl[\cvgerr(1,t-1)\E\bigl[\alpha-e_t \mid \mathcal{F}_{t-1}\bigr]\Bigr]
       +\E\bigl[(\alpha-e_t)^2\bigr] \nonumber\\       
&\qquad=2\E\Bigl[\cvgerr(1,t-1)\big(\alpha-\tccvg(t)\big)\Bigr]
       +\E\bigl[(\alpha-e_t)^2\bigr] \notag\\
&\qquad\geq 2\E\Bigl[\cvgerr(1,t-1)\big(\alpha-\tccvg(t)\big)\Bigr]
       +\min\big\{\alpha^2,(1-\alpha)^2\big\},
\label{eq:square-identity}
\end{align}
where in the last line  we use the binary-valued nature of $e_t$ to derive
$$
(\alpha-e_t)^2\ge\min\big\{\alpha^2,(1-\alpha)^2\big\}>0.
$$
Summing~\eqref{eq:square-identity} over $t=\lfloor T/2 \rfloor +1,\ldots,T$ and telescoping the differences of squares  yield
\begin{align}
\frac{T}{2}\min\big\{\alpha^{2},(1-\alpha)^{2}\big\} & \leq\sum_{t=\lfloor T/2 \rfloor+1}^{T}\E\Bigl[\big(\cvgerr(1,t)\big)^{2}-\big(\cvgerr(1,t-1)\big)^{2}\Bigr] \notag\\
&\qquad -2\sum_{t=\lfloor T/2 \rfloor+1}^{T}\E\Bigl[\cvgerr(1,t-1)\big(\alpha-\tccvg(t)\big)\Bigr]\notag\\
 & \leq\E\Bigl[\big(\cvgerr(1,T)\big)^{2}\Bigr]+2\sum_{t=\lfloor T/2 \rfloor+1}^{T}\E\Bigl[(t-1)\ltcvg(t-1)\cdot\big|\alpha-\tccvg(t)\big|\Bigr]\notag\\
 & \leq T^{2}\E\Bigl[\big(\ltcvg(T)\big)^{2}\Bigr]+2\sum_{t=\lfloor T/2 \rfloor+1}^{T}\Clt(t-1)^{1-\alt}\E\Bigl[\big|\alpha-\tccvg(t)\big|\Bigr] \notag\\
 & \le\Clt^{2}T^{2(1-\alt)}+2\Clt \sum_{t=\lfloor T/2 \rfloor+1}^{T}t^{1-\alt}\sqrt{\E\bigl[(\tccvg(t)-\alpha)^{2}\bigr]},
\label{eq:finite-lower}
\end{align}
where the last two lines make use of the condition~\eqref{eq:ltc-objective}, and the final inequality also applies the Cauchy-Schwarz inequality $\mathbb{E}[|X|]\leq \sqrt{\mathbb{E}[X^2]}$. 

Moreover, for sufficiently large $T$, the condition~\eqref{eq:mse-objective} also requires that
\[
\sqrt{\E\bigl[(\tccvg(t)-\alpha)^{2}\bigr]}
\leq \Ctc t^{-\atc}
\qquad \text{for all }t\ge T/2. 
\]
Substituting this bound into~\eqref{eq:finite-lower} and dividing both sides by $T$, we arrive at
\begin{align}
\frac{1}{2}\min\big\{\alpha^{2},(1-\alpha)^{2}\big\}
&\leq 
\Clt^{2}T^{1-2\alt}+2\Clt\Ctc T^{-1}\sum_{t=\lfloor T/2 \rfloor+1}^{T}t^{1-\alt-\atc} \notag\\
&\leq 
\Clt^{2}T^{1-2\alt}+2\Clt\Ctc (T/2)^{1-\alt-\atc}. 
\label{eq:exponent-lower}
\end{align}
In the last inequality, we use the basic fact that $t^{1-\alt-\atc}\leq (T/2)^{1-\alt-\atc}$ for all $t\geq T/2$, which holds because $\alt+\atc>1$. 

Consequently, 
when $\alt>1/2$ and $\alt+\atc>1$, both terms on the right-hand side of \eqref{eq:exponent-lower} converge to zero as $T\to\infty$. This contradicts the strictly positive lower bound on the left-hand side (given that $\alpha$ is bounded away from 0 and 1) and, in turn, completes the proof of Part~(i).

\paragraph{Proof of Part~(ii).} 
This part can be proven by invoking \citet[Proposition~4.3]{liang2026}. In fact, taking $n=T-1$ in \citet[Proposition~4.3]{liang2026} and applying the Cauchy-Schwarz inequality, we can show the existence of an i.i.d.~model such that
\begin{align}
\sqrt{\E\bigl[\big(\tccvg(T)-\alpha\big)^2\bigr]}
\geq \E\bigl[\big|\tccvg(T)-\alpha\big|\bigr]
=\Omega\big(1/\sqrt{T}\big).
\end{align}
This readily implies that $\atc \leq 1/2$. 

%% file: appendices/01_barrier_proofs.tex
\section{Analysis for \CBIC (proofs of Theorems~\ref{prop:buffer}-\ref{thm:upper})}
\label{app:upper}
Throughout this appendix, $0\le \alt\le1$, $c\ge1$, and $\eta_t$ is defined by \eqref{eq:gain}, so that, for $|x|<ct^{1-\alt}$,
\[
\eta_t(x)=\frac{c_{\eta}}{c^2t^{2(1-\alt)}-x^2},
\qquad c_{\eta}\ge1.
\]
At $|x|=ct^{1-\alt}$, the boundary convention in \eqref{eq:gain} gives $\eta_t(x)=+\infty$.
The training-conditional MSE guarantee also holds for every $c_{\eta}\ge1$. Constants denoted by $A$ or $C$ are finite, may depend on $\alpha,\alt,c,c_{\eta}$, and are uniform over time and the continuous score distribution. Their values may increase between displays.

%
%
%

\subsection{Proof of Theorem~\ref{prop:buffer}}
\label{sec:proof:prop:buffer}

To prove Theorem~\ref{prop:buffer}, it suffices to show that
\begin{equation}
|\cvgerr(1,t)|\le ct^{1-\alt}
\qquad \text{for all }t\geq 1.  
\label{eq:induction-cvgerr}
\end{equation}
In what follows, we establish this bound by induction.

Let us first look at the base case with $t=1$. Given that $\cvgerr(1,0)=0$ and 
$q_1=+\infty$, one has 
$$
\cvgerr(1,1)=\alpha \in [0,c],$$ 
where the last relation holds since $c\geq 1$. This clearly satisfies~\eqref{eq:induction-cvgerr}.

Now suppose that  $|\cvgerr(1,t-1)|\le c(t-1)^{1-\alt}$ for some $t\ge2$. Since $1-\alt \geq 0$, it holds that
\[
|\cvgerr(1,t-1)|\le c(t-1)^{1-\alt}\leq  ct^{1-\alt}.
\]
Thus, $\cvgerr(1,t-1)$ lies in the domain of $\eta_t(\cdot)$ in~\eqref{eq:gain}.
%

Recall that  $ct^{1-\alt}\ge1$ and $c_{\eta}\ge1$. 
For notational convenience, write $x=\cvgerr(1,t-1)$, and divide into three cases. 
\begin{itemize}
    \item {\em Case 1: $ ct^{1-\alt}-\alpha \leq x \leq ct^{1-\alt}$.} Observing that $z\mapsto z\eta_t(z)$ is an increasing function and that
    \begin{align*}
\bigl(ct^{1-\alt}-\alpha\bigr)
\eta_t\bigl(ct^{1-\alt}-\alpha\bigr)
&=c_\eta\frac{ct^{1-\alt}-\alpha}
{\alpha\bigl(2ct^{1-\alt}-\alpha\bigr)}
\ge \frac{ct^{1-\alt}-\alpha}
{\alpha\bigl(2ct^{1-\alt}-\alpha\bigr)}
\ge \frac{1-\alpha}{\alpha(2-\alpha)},
    \end{align*}
    we invoke~\eqref{eq:algorithm} and \eqref{eq:quantile-map} to derive 
    $
        q_t=-\infty,
    $
    and hence $e_t=1$. This together with $ct^{1-\alt}\ge1$ results in 
\[
\cvgerr(1,t)=x-(1-\alpha) \in [0,x].
\]

    \item {\em Case 2: $-ct^{1-\alt} \leq x\le -ct^{1-\alt}+1-\alpha$.} 
    Note that the function $z\mapsto z\eta_t(z)$ is odd and increasing, and observe that 
\begin{align*}
\bigl(ct^{1-\alt}-(1-\alpha)\bigr)
\eta_t\bigl(ct^{1-\alt}-(1-\alpha)\bigr)
&=c_\eta\frac{ct^{1-\alt}-(1-\alpha)}
{(1-\alpha)\bigl(2ct^{1-\alt}-(1-\alpha)\bigr)}
\\
&\ge
\frac{ct^{1-\alt}-(1-\alpha)}
{(1-\alpha)\bigl(2ct^{1-\alt}-(1-\alpha)\bigr)}
\ge \frac{\alpha}{(1-\alpha)(1+\alpha)}.
\end{align*}
It follows that
$q_t=+\infty$, and as a result, $e_t=0$. This together with $ct^{1-\alt}\ge1$ implies that
\[
\cvgerr(1,t)=x+\alpha\in [x,0].
\]

\item {\em Case 3: $-ct^{1-\alt}+1-\alpha < x < ct^{1-\alt}-\alpha$.} 
In this case, 
\[
\cvgerr(1,t)=x + \alpha - e_t \in \{x+\alpha, x-(1-\alpha)\} \subseteq 
[-ct^{1-\alt},ct^{1-\alt}]. 
\]
\end{itemize} 
Consequently, in all cases, one has $
\cvgerr(1,t)
\in [-ct^{1-\alt},ct^{1-\alt}]$. This proves \eqref{eq:induction-cvgerr} and hence Theorem~\ref{prop:buffer} by induction.

\subsection{Proof of Theorem~\ref{thm:upper}}
\label{sec:proof-thm:upper}

For $\alt=1$, the conclusion follows immediately from $|\tccvg(t)-\alpha|\le1$. Throughout the remainder of this subsection, it suffices to assume that $0\le\alt<1$. In the following, we define $x_t \coloneqq \cvgerr(1,t-1)$. 

At time \(t\), \CBIC passes the quantile
level \(1-\alpha-x_t\eta_t(x_t)\) --- or equivalently, the miscoverage level \(\alpha+x_t\eta_t(x_t)\) --- to the empirical quantile function \(\mathsf{quantile}_t(\cdot)\). Given how $\mathsf{quantile}_t(\cdot)$ handles inputs outside \([0,1]\), the effective miscoverage level becomes this value
clipped to \([0,1]\).  For this reason, we
first analyze the mean square of the ``clipped'' quantile-level correction, as stated in the lemma below.  The proof can be found in Section~\ref{sec:proof-lem:corretion}. 
\begin{lemma}
\label{lem:correction}
Suppose the assumptions of Theorem~\ref{thm:upper} hold. 
Define
\begin{align}
g_t(x)\coloneqq \clip\bigl(\alpha+x\eta_t(x),0,1\bigr)-\alpha,
\label{eq:defn-gt-clip}
\end{align}
where $\clip(v,0,1)\coloneqq \min\{1,\max\{0,v\}\}$ truncates \(v\) to the interval $[0,1]$. 
Then for every $c_{\eta}\ge1$, one has
\[
\E\Bigl[g_t\bigl(\cvgerr(1,t-1)\bigr)^2\Bigr]
\le C_0 t^{-2(1-\alt)},\qquad t\ge1
\]
for some large enough constant $C_0>0$ independent of $t$. 
\end{lemma}

With Lemma~\ref{lem:correction} in place, we are positioned to establish Theorem~\ref{thm:upper}. To do so, we find it helpful to define \(K_t\in\{0,\ldots,t\}\) as
\begin{align}
K_t\coloneqq
\begin{cases}
0, & \text{if } 1-\alpha-x_t\eta_t(x_t)\le 0,\\
\big\lceil t \big(
1-\alpha-x_t\eta_t(x_t)
\big)\big\rceil, & \text{if } 0<1-\alpha-x_t\eta_t(x_t)<1,\\
t, & \text{if } 1-\alpha-x_t\eta_t(x_t)\ge 1,
\end{cases}
\label{eq:defn-Kt-proof}
\end{align}
which corresponds to the selected rank when computing $q_t$ (see~\eqref{eq:algorithm}). As shown in the proof of Lemma~\ref{lem:correction} (see~\eqref{eq:ej-Rj-measurable}), $x_t$ is $\mathcal R_{t-1}$-measurable, so $K_t$ is also $\mathcal R_{t-1}$-measurable. As an immediate consequence of~\eqref{eq:defn-Kt-proof} and~\eqref{eq:defn-gt-clip}, we have
\begin{align}
0\le \frac{K_t}{t}-(1-\alpha-g_t(x_t))\le \frac{1}{t}.
\label{eq:Kt-gt-approx}
\end{align}
This approximation result motivates us to replace $1-\alpha - \frac{K_t}{t}$ with $g_t(x_t)$ in the subsequent analysis.

Since $q_t$ is $\mathcal F_{t-1}$-measurable and $s_t$ is independent of
$\mathcal F_{t-1}$ with CDF $\F$, the training-conditional miscoverage
probability obeys
\begin{align}
\tccvg(t)
=\P(s_t>q_t\mid\mathcal F_{t-1})
=1-\F(q_t).
\label{eq:tccvg-cond-Ft}
\end{align}
It remains to analyze $\F(q_t)$.  When the scores are i.i.d.\ with continuous CDF $\F(\cdot)$, the quantities
$\{\F(s_j)\}_{j<t}$ are i.i.d.\ $\mathsf{Unif}(0,1)$ random variables, and their
relative ordering is independent of their order statistics. Given that $K_t$ is $\mathcal R_{t-1}$-measurable,  it follows that, conditional on $\mathcal R_{t-1}$:
\begin{itemize}
    \item if $1\le K_t\le t-1$, then $q_t$ is the $K_t$-th order statistic
of the $t-1$ past scores; thus, $\F(q_t)$ is the $K_t$-th order statistic
of $t-1$ i.i.d.\ $\mathsf{Unif}(0,1)$ variables, and hence has distribution
$\mathsf{Beta}(K_t,t-K_t)$; 

    \item if $K_t=t$, then $\F(q_t)=1$;
    \item if $K_t=0$, then $\F(q_t)=0$.
\end{itemize}
In all these cases, we can readily calculate that
\begin{align}
\E\bigl[\F(q_t)\mid\mathcal R_{t-1}\bigr]=\frac{K_t}{t},\qquad
\mathsf{Var}\bigl(\F(q_t)\mid\mathcal R_{t-1}\bigr)
=\frac{K_t(t-K_t)}{t^2(t+1)}.
\label{eq:Fqt-moments}
\end{align}
Taking expectation in~\eqref{eq:tccvg-cond-Ft} and using~\eqref{eq:Fqt-moments}, we can demonstrate that
\begin{align*}
\E\bigl[(\tccvg(t)-\alpha)^2\bigr]
&=\E\Bigl[\E\bigl[(\tccvg(t)-\alpha)^2 \mid \mathcal{R}_{t-1}\bigr]\Bigr]
=\E\left[\frac{K_t(t-K_t)}{t^2(t+1)}
 +\left(1-\frac{K_t}{t}-\alpha\right)^2\right]\\
&\overset{\text{(a)}}{\le}\frac1{4(t+1)}
 +\E\bigg[ \bigg(|g_t(x_t)|+\frac{1}{t}\bigg)^2\bigg]\\ 
&\le\frac1{4(t+1)}
 +2\E\bigl[g_t(x_t)^2\bigr]
 +\frac2{t^2}\\
&\overset{\text{(b)}}{\le} O\bigl(t^{-1}+t^{-2(1-\alt)}\bigr).
\end{align*}
Here, (a) follows from the elementary inequality $K_t(t-K_t)\le t^2/4$ and \eqref{eq:Kt-gt-approx}, 
whereas (b) invokes Lemma~\ref{lem:correction}. This in turn establishes the advertised bound~\eqref{eq:upper-mse}.

\subsection{Proof of Lemma~\ref{lem:correction}}
\label{sec:proof-lem:corretion}

The proof is composed of several steps, detailed below.

\paragraph{Notation and preliminaries.} 
For every $t\ge 0$, let \(\mathcal R_{t}\) denote the sigma-field
generated by the relative order of the first \(t\)
scores:
\begin{align}
\mathcal R_{t}\coloneqq
\sigma\bigl(\ind\{s_i<s_j\}:1\le i<j\le t\bigr)
\subseteq \mathcal F_{t},
\label{eq:defn-Rt-rank}
\end{align}
where $\mathcal{R}_0$ is the trivial sigma-field, and we recall that $\mathcal F_{t}$ contains the full history up to time $t$. Since the scores are i.i.d.~with a continuous CDF, they are almost surely distinct. We claim that 
\begin{equation}
e_j\text{ and }\cvgerr(1,j)\text{ are }\mathcal R_j\text{-measurable},\qquad \forall j\geq 1. 
\label{eq:ej-Rj-measurable}
\end{equation}
\begin{proof}[Proof of \eqref{eq:ej-Rj-measurable}]
This
follows by induction. At \(j=1\), one has \(q_1=+\infty\) and hence \(e_1=0\) and \(\cvgerr(1,1)=\alpha\). For
\(j\ge2\), suppose \(\cvgerr(1,j-1)\) is
\(\mathcal R_{j-1}\)-measurable. The quantile level at round \(j\) is
then \(\mathcal R_{j-1}\)-measurable, and $\mathsf{quantile}_j(\cdot)$ (and hence $q_j$) selects an
order statistic of the first \(j-1\) scores, or $\pm \infty$. Thus, \(e_j=\ind\{s_j>q_j\}\) is determined by \(K_j\) and the insertion
rank of \(s_j\) among the first \(j\) scores, so it is
\(\mathcal R_j\)-measurable. This also  implies that 
\(\cvgerr(1,j)\) is \(\mathcal R_j\)-measurable. 
\end{proof}

In addition, fix a constant
\begin{equation}
L\ge\max\big\{256,c_{\eta}/(2\min\{\alpha,1-\alpha\})\big\}.
\label{eq:shift-L-proof}
\end{equation}

\paragraph{Step 1: calculating moments of one-step coverage error.}
In this step, we analyze the first and second moments of the one-step coverage error  $\alpha - e_t$. Recall the selected rank $K_t\in \{0,\dots,t\}$ defined in~\eqref{eq:defn-Kt-proof}. 
By the definition of \(\mathsf{quantile}_t(\cdot)\), \(K_t=0\) implies
\(q_t=-\infty\), \(K_t=t\) yields \(q_t=+\infty\), 
while \(1\le K_t< t\) gives \(q_t\) as the
\(K_t\)-th smallest element of the previous scores $\{s_1,\ldots,s_{t-1}\}$. Since \(1-\alpha-x_t\eta_t(x_t)\) is fully determined
by the past coverage errors $\{e_1,\dots,e_{t-1}\}$, it is easily seen from~\eqref{eq:ej-Rj-measurable}  that \(K_t\) is \(\mathcal R_{t-1}\)-measurable.

Since the scores are i.i.d.~with a continuous CDF, the rank of $s_t$ among $\{s_1,\ldots,s_t\}$ is uniformly distributed on $\{1,\ldots,t\}$ conditional on $\mathcal R_{t-1}$. Therefore,
\begin{align}
\E\bigl[e_t\mid\mathcal R_{t-1}\bigr]
&=\P\bigl(s_t>q_t\mid\mathcal R_{t-1}\bigr)\nonumber\\
&=\P\!\left(\text{$s_t$ exceeds at least $K_t$ of $s_1,\ldots,s_{t-1}$}
\,\middle|\,\mathcal R_{t-1}\right)
=1-\frac{K_t}{t}.
\label{eq:rank-drift}
\end{align}
In view of~\eqref{eq:defn-Kt-proof} and the definition~\eqref{eq:defn-gt-clip} of $g_t(\cdot)$, it can be easily verified that
$$
0\le \frac{K_t}{t}-(1-\alpha-g_t(x_t))\le \frac{1}{t}.
$$ 
Combining this with \eqref{eq:rank-drift} and $e_t^2=e_t$ and $|1-2\alpha|\leq 1$, we arrive at
\begin{subequations}
\label{eq:rank-second-moment}
\begin{align}
0&\le\E\bigl[\alpha-e_t\mid\mathcal R_{t-1}\bigr]+g_t(x_t)
\le\frac1t,\\
\E\bigl[(\alpha-e_t)^2\mid\mathcal R_{t-1}\bigr]
&=\alpha^2+(1-2\alpha)\left(1-\frac{K_t}{t}\right)
\le\alpha(1-\alpha)+|g_t(x_t)|+\frac1t.
\end{align}
\end{subequations}

\paragraph{Step 2: bounding $g_t(\cdot)$ through a shifted barrier function.}
For a  fixed constant $L$ (see~\eqref{eq:shift-L-proof}), 
introduce the shifted barrier function as follows:
\begin{align}
V_t(x)\coloneqq
\left(1-\frac{x^2}{(ct^{1-\alt}+L)^2}\right)^{-2},
\label{eq:shifted-potential}
\end{align}
which, as we shall see shortly, serves as a sort of Lyapunov function.  
Now, we link $g_t(\cdot)$ with this shifted barrier function. Towards this, we begin by noting the basic properties  $|g_t(x)|\le |x|\eta_t(x)$ and $|g_t(x)|\le1$, which follow immediately from~\eqref{eq:defn-gt-clip}. To link $g_t(\cdot)$ with $V_t(\cdot)$, we divide into two cases. 
\begin{itemize}
\item 
For every $|x|<ct^{1-\alt}$, it follows that
\begin{align*}
|g_t(x)|\bigl((ct^{1-\alt}+L)^2-x^2\bigr)
&=|g_t(x)|\bigl(c^2t^{2(1-\alt)}-x^2\bigr)
       +|g_t(x)|\bigl(2Lct^{1-\alt}+L^2\bigr)\\
&\le |x|\eta_t(x)\bigl(c^2t^{2(1-\alt)}-x^2\bigr)
       +2Lct^{1-\alt}+L^2\\
&=c_{\eta}|x|+2Lct^{1-\alt}+L^2\\
&\le (c_{\eta}+2L)(ct^{1-\alt}+L).
\end{align*}

\item 
When $|x|=ct^{1-\alt}$, one has
\begin{align*}
|g_t(x)|\bigl((ct^{1-\alt}+L)^2-x^2\bigr)
&=|g_t(x)|\bigl(c^2t^{2(1-\alt)}-x^2\bigr)
       +|g_t(x)|\bigl(2Lct^{1-\alt}+L^2\bigr)\\
&=|g_t(x)|\bigl(2Lct^{1-\alt}+L^2\bigr) \\
&\le 2Lct^{1-\alt}+L^2
\le (c_{\eta}+2L)(ct^{1-\alt}+L).
\end{align*}
\end{itemize}
Squaring both sides of the preceding inequalities and rearranging terms, we reach
\begin{equation}
g_t(x)^2\le
\frac{(c_{\eta}+2L)^2}{(ct^{1-\alt}+L)^2}V_t(x)
\qquad \text{for all } |x|\leq ct^{1-\alt}. 
\label{eq:correction-potential}
\end{equation}

\paragraph{Step 3: establishing a uniform upper bound on $\E[V_t(x_t)]$.}
With~\eqref{eq:correction-potential} in place, it suffices to upper bound
\(\sup_{t\ge1}\E[V_t(x_t)]\).
To do so, we resort to the following key lemma, whose proof is deferred to Section~\ref{sec:proof-potential-drift}.
\begin{lemma}
\label{lem:potential-drift}
Suppose the assumptions of Theorem~\ref{thm:upper} hold. Let \(L\) satisfy~\eqref{eq:shift-L-proof} and let \(V_t\) be defined by~\eqref{eq:shifted-potential}. There exists a constant \(A\ge1\), independent of \(t\), such that, for every \(t\ge1\), almost surely,
\begin{equation}
\E\bigl[V_t(x_t+\alpha-e_t)-V_t(x_t)\bigm|\mathcal R_{t-1}\bigr]
\le\frac{A-V_t(x_t)^2/16}{(ct^{1-\alt}+L)^2}.
\label{eq:lyapunov}
\end{equation}
\end{lemma}
\noindent  
In words, Lemma~\ref{lem:potential-drift} provides a Lyapunov-type drift bound for
the cumulative coverage error: when $V_t(x_t)$ is sufficiently large,
its expected one-step change is negative; this property helps control the
dynamics of $V_t(x_t)$ and prevent $\mathbb{E}[V_t(x_t)]$ from blowing up.

Armed with Lemma~\ref{lem:potential-drift}, we now establish a uniform bound on 
$$
v_t\coloneqq \E[V_t(x_t)].
$$ 
Recall that we have shown in the proof of Theorem~\ref{prop:buffer} that \(|x_t|\le ct^{1-\alt}<ct^{1-\alt}+L\) always holds; as a result, \(v_t\) is finite. Also, for every \(|y|\le ct^{1-\alt}\), it is easily seen that
\[
    V_{t+1}(y)\le V_t(y).
\]
Taking expectation in~\eqref{eq:lyapunov} from Lemma~\ref{lem:potential-drift} and applying Jensen's inequality, we obtain
\begin{align}
v_{t+1}
= \E[V_{t+1}(x_{t+1})]
&\le \E[V_t(x_{t+1})]
\le v_t+
\frac{A-\E[V_t(x_t)^2]/16}{(ct^{1-\alt}+L)^2}\le v_t+
\frac{A-v_t^2/16}{(ct^{1-\alt}+L)^2}.
\label{eq:potential-recursion}
\end{align}
If \(v_t>4\sqrt A\), then \(A-v_t^2/16<0\), hence \(v_{t+1}\le v_t\). If \(v_t\le4\sqrt A\), then \((ct^{1-\alt}+L)\ge c+L\) and
\[
v_{t+1}\le4\sqrt A+\frac{A}{(c+L)^2}.
\]
Since \(x_1=\cvgerr(1,0)=0\), we have \(v_1=V_1(0)=1\). Therefore, we can readily show by induction that
\[
v_t\leq \max\left\{1,\ 4\sqrt A+\frac{A}{(c+L)^2}\right\},
\qquad \forall t\geq 1.
\]
Combine this with \eqref{eq:correction-potential} and the bound \((ct^{1-\alt}+L)\ge
ct^{1-\alt}\) to derive
\[
\E[g_t(x_t)^2]
\le \frac{(c_{\eta}+2L)^2}{(ct^{1-\alt}+L)^2}\,v_t
\le \frac{(c_{\eta}+2L)^2\max\left\{1,\ 4\sqrt A+\frac{A}{(c+L)^2}\right\}}{c^2}\,t^{-2(1-\alt)}
\]
as claimed.

\subsection{Proof of Lemma~\ref{lem:potential-drift}}
\label{sec:proof-potential-drift}

We prove the advertised bound~\eqref{eq:lyapunov} with the aid of the one-step moment bounds in~\eqref{eq:rank-second-moment}.

\paragraph{Step 1: analyzing one-step changes of the shifted barrier.}
Consider any $t\geq 1$. 
Note that we have shown in the proof of Theorem~\ref{prop:buffer} (see Section~\ref{sec:proof:prop:buffer}) that
$$x_t \in [-ct^{1-\alt},ct^{1-\alt}],\qquad x_t+\alpha-e_t \in [-ct^{1-\alt},ct^{1-\alt}].$$ 
On this interval, elementary calculation reveals that, for all $y\in [-ct^{1-\alt},ct^{1-\alt}]$,
\begin{subequations}
\label{eq:Vprime-Vprime2-calculate}
\begin{align}
V_t'(y)
&=
\frac{4y}{(ct^{1-\alt}+L)^2}
\left(1-\frac{y^2}{(ct^{1-\alt}+L)^2}\right)^{-3}; \\
V_t''(y) &=
\frac{
4\left(1+\dfrac{5y^2}{(ct^{1-\alt}+L)^2}\right)
}{
(ct^{1-\alt}+L)^2
\left(1-\dfrac{y^2}{(ct^{1-\alt}+L)^2}\right)^4
} \geq 0, \qquad 
\bigg| \frac{{\rm d}}{{\rm d}y}\log V_t''(y) \bigg| \le \frac{7}{L}.
\end{align}
\end{subequations}
Since $|\alpha-e_t|\le1$ and $e^{7/L}\le33/32$, Taylor's theorem reveals that
\[
V_t(x_t+\alpha-e_t)-V_t(x_t)
\leq 
V_t'(x_t)(\alpha-e_t)
+\frac12 \sup_{y:\, |y|\leq ct^{1-\alt}, |y-x_t|\leq 1} V_t''(y) (\alpha-e_t)^2.
\]
Combining this bound with the fact that
\[
V_t''(y)\le e^{7/L}V_t''(x_t)
\le \frac{33}{32}V_t''(x_t)
\]
for every $y$ obeying $|y|\leq ct^{1-\alt}$ and $|y-x_t|\leq 1$,  and using the measurability established in~\eqref{eq:ej-Rj-measurable}, we arrive at
\begin{align}
&\E\bigl[V_t(x_t+\alpha-e_t)-V_t(x_t)\bigm|\mathcal R_{t-1}\bigr]\nonumber\\
&\quad\le
V_t'(x_t)\E\bigl[\alpha-e_t\mid\mathcal R_{t-1}\bigr]
+\frac{33}{64}V_t''(x_t)
\E\bigl[(\alpha-e_t)^2\mid\mathcal R_{t-1}\bigr]
\label{eq:calculation-Vt-1step-bound}\\
&\quad=
-|V_t'(x_t)|\,|g_t(x_t)|
+V_t'(x_t)\Bigl(\E\bigl[\alpha-e_t\mid\mathcal R_{t-1}\bigr]+g_t(x_t)\Bigr)\nonumber\\
&\qquad\quad
+\frac{33}{64}V_t''(x_t)
\E\bigl[(\alpha-e_t)^2\mid\mathcal R_{t-1}\bigr]\nonumber\\
&\quad\overset{\eqref{eq:rank-second-moment}}{\le}
-|V_t'(x_t)|\,|g_t(x_t)|+\frac{|V_t'(x_t)|}{t}
+\frac{33}{64}V_t''(x_t)
\left(\alpha(1-\alpha)+|g_t(x_t)|+\frac1t\right).
\label{eq:remainder}
\end{align}
Here, the equality relies on the fact that \(V_t'(x_t)\) and \(g_t(x_t)\) have the same sign.

\paragraph{Step 2: simplifying the bound~\eqref{eq:remainder}.}
We now establish~\eqref{eq:lyapunov} from~\eqref{eq:remainder} by considering two cases.
\begin{itemize}
\item 
{\em Case 1: $|x_t|\ge(ct^{1-\alt}+L)/\sqrt2$.} 
We first note that elementary calculation as well as the choice of $L$ results in 
\begin{align}
|g_t(x_t)|\ge
\frac{c_{\eta}|x_t|}{(ct^{1-\alt}+L)^2-x_t^2},
\qquad
\frac{V_t''(x_t)}{|V_t'(x_t)|}\le\frac3L,
\label{eq:gt-lower-bound}
\end{align}
whose proofs are deferred to the end of this subsection. 
Given the second inequality in \eqref{eq:gt-lower-bound} and $L\geq 256$, the terms in
\eqref{eq:remainder} proportional to \(|g_t(x_t)|\) satisfy
\[
-|V_t'(x_t)|\,|g_t(x_t)|
+\frac{33}{64}V_t''(x_t)|g_t(x_t)|
\le -\frac{63}{64}|V_t'(x_t)|\,|g_t(x_t)|,
\]
and the terms proportional to \(1/t\) satisfy
\[
\frac{|V_t'(x_t)|}{t}
+\frac{33}{64}\frac{V_t''(x_t)}{t}
\le \frac{2|V_t'(x_t)|}{t}.
\]
These in turn lead to the simplified upper bound
\begin{equation}
\begin{aligned}
&\E\bigl[V_t(x_t+\alpha-e_t)-V_t(x_t)
          \mid\mathcal R_{t-1}\bigr]\\
&\quad\le
-\frac{63}{64}|V_t'(x_t)|\,|g_t(x_t)|
+\frac{33}{64}\alpha(1-\alpha)V_t''(x_t)
+\frac{2|V_t'(x_t)|}{t}.
\end{aligned}
\label{eq:case1-simplified}
\end{equation}
We next bound the three terms on the right-hand side of~\eqref{eq:case1-simplified} separately. The derivative formulas in~\eqref{eq:Vprime-Vprime2-calculate} and the lower bound~\eqref{eq:gt-lower-bound} give
\begin{subequations}
\label{eq:case1-three-terms}
\begin{align}
|V_t'(x_t)|\,|g_t(x_t)|
&=\frac{4|x_t|}{(ct^{1-\alt}+L)^2}
\left(1-\frac{x_t^2}{(ct^{1-\alt}+L)^2}\right)^{-3}|g_t(x_t)|\nonumber\\
&\overset{\eqref{eq:gt-lower-bound}}{\ge}
\frac{4|x_t|}{(ct^{1-\alt}+L)^2}
\left(1-\frac{x_t^2}{(ct^{1-\alt}+L)^2}\right)^{-3}
\frac{c_{\eta}|x_t|}{(ct^{1-\alt}+L)^2-x_t^2}\nonumber\\
&=\frac{4c_{\eta}x_t^2}{(ct^{1-\alt}+L)^4}
\left(1-\frac{x_t^2}{(ct^{1-\alt}+L)^2}\right)^{-4}
=\frac{4c_{\eta}x_t^2V_t(x_t)^2}{(ct^{1-\alt}+L)^4},
\label{eq:case1-cross}\\
V_t''(x_t)
&=\frac{4V_t(x_t)^2}{(ct^{1-\alt}+L)^2}
\left(1+\frac{5x_t^2}{(ct^{1-\alt}+L)^2}\right),
\label{eq:case1-curvature}\\
\frac{2|V_t'(x_t)|}{t}
&=\frac{8|x_t|V_t(x_t)^{3/2}}{t(ct^{1-\alt}+L)^2}
\le\frac{8V_t(x_t)^{3/2}}{t(ct^{1-\alt}+L)}\nonumber\\
&=\frac{8V_t(x_t)^{3/2}}{(ct^{1-\alt}+L)^2}\frac{ct^{1-\alt}+L}{t}
\overset{\text{(a)}}{\le}
\frac{V_t(x_t)^2/16+A}{(ct^{1-\alt}+L)^2}.
\label{eq:case1-rounding}
\end{align}
\end{subequations}
Here, (a) uses \((ct^{1-\alt}+L)/t\le c+L\) and Young's inequality, for a sufficiently large constant \(A\) independent of \(t\).
Substituting all three bounds in~\eqref{eq:case1-three-terms} into~\eqref{eq:case1-simplified}, and using \(c_{\eta}\ge1\), \(\alpha(1-\alpha)\le1/4\), and \(x_t^2\ge(ct^{1-\alt}+L)^2/2\), we obtain
\[
\begin{aligned}
&\E\bigl[V_t(x_t+\alpha-e_t)-V_t(x_t)
          \mid\mathcal R_{t-1}\bigr]\\
&\quad\le
\left(\frac{33}{64}-\frac{87x_t^2}{64(ct^{1-\alt}+L)^2}\right)
\frac{V_t(x_t)^2}{(ct^{1-\alt}+L)^2}
+\frac{V_t(x_t)^2/16+A}{(ct^{1-\alt}+L)^2}\\
&\quad\le
-\frac{V_t(x_t)^2}{8(ct^{1-\alt}+L)^2}
+\frac{V_t(x_t)^2/16+A}{(ct^{1-\alt}+L)^2}
=
\frac{A-V_t(x_t)^2/16}{(ct^{1-\alt}+L)^2}.
\end{aligned}
\]

\item {\em Case 2: \(|x_t|<(ct^{1-\alt}+L)/\sqrt2\).}
In this case, one has
\(1-x_t^2/(ct^{1-\alt}+L)^2>1/2\), and hence \(V_t(x_t)\le4\). Elementary calculus
also gives
\[
|V_t'(x_t)|\le \frac{16\sqrt2}{(ct^{1-\alt}+L)},
\qquad
V_t''(x_t)\le \frac{224}{(ct^{1-\alt}+L)^2}.
\]
In \eqref{eq:remainder}, the term
\(-|V_t'(x_t)|\,|g_t(x_t)|\) is nonpositive and can be discarded. 
Using \(|g_t(x_t)|\le1\), \(\alpha(1-\alpha)\le1/4\), and
\((ct^{1-\alt}+L)/t\le c+L\), we can upper bound the remaining terms by
\[
C_1\left(\frac{1}{(ct^{1-\alt}+L) t}+\frac{1}{(ct^{1-\alt}+L)^2}\right)
\le \frac{C_1(1+c+L)}{(ct^{1-\alt}+L)^2},
\]
where \(C_1>0\) is some constant independent of \(t\). Since \(V_t(x_t)^2/16\le1\),
choosing \(A\ge C_1(1+c+L)+1\) establishes \eqref{eq:lyapunov} for this case.
\end{itemize}

\paragraph{Proof of inequalities in~\eqref{eq:gt-lower-bound}.}
We have already shown in the proof of Theorem~\ref{prop:buffer} that
\(|x_t|\le ct^{1-\alt}\). Consider the case where
\(|x_t|\ge (ct^{1-\alt}+L)/\sqrt2>0\).
By \(|x_t|\le ct^{1-\alt}\) and~\eqref{eq:shift-L-proof}, it is seen that
\[
\frac{c_{\eta}|x_t|}{(ct^{1-\alt}+L)^2-x_t^2}
\le\frac{c_{\eta}}{2L}
\le\min\{\alpha,1-\alpha\}.
\]
This taken together with the basic fact
$\frac{c_{\eta}|x_t|}{(ct^{1-\alt}+L)^2-x_t^2}
\le |x_t|\eta_t(x_t)$
establishes, by~\eqref{eq:defn-gt-clip}, the first claimed bound in \eqref{eq:gt-lower-bound}.

Regarding the second claimed bound in \eqref{eq:gt-lower-bound}, the first and second derivatives of \(V_t\) (see \eqref{eq:Vprime-Vprime2-calculate}) give
\[
\frac{V_t''(x_t)}{|V_t'(x_t)|}
=
\frac{(ct^{1-\alt}+L)^2+5x_t^2}
{|x_t|(ct^{1-\alt}+L+|x_t|)(ct^{1-\alt}+L-|x_t|)}.
\]
Since \((ct^{1-\alt}+L)/\sqrt2\le |x_t|<ct^{1-\alt}+L\), one has
\[
 (ct^{1-\alt}+L)^2+5x_t^2\le
 3|x_t|(ct^{1-\alt}+L+|x_t|)
 .\]
Taken together with \(ct^{1-\alt}+L-|x_t|\ge L\), this yields
\[
\frac{V_t''(x_t)}{|V_t'(x_t)|}
\le\frac{3}{ct^{1-\alt}+L-|x_t|}\le\frac3L.
\]

%% file: appendices/06_hard_truncation.tex
\section{Suboptimality of hard truncation under the training-conditional RMSE criterion (proof of Theorem~\ref{prop:ht-mse-lower})}
\label{app:ht-mse}

To analyze the hard-truncation rule \eqref{eq:hard-truncation}, we find it helpful to define the indicator
\begin{align}
I_t\coloneqq\ind\Bigl\{
\cvgerr(1,t-1)<-ct^{1-\alt}+1-\alpha
\ \text{or}\ %
\cvgerr(1,t-1)>ct^{1-\alt}-\alpha
\Bigr\}.
\end{align}
Clearly, when $I_t=1$, the hard-truncation rule sets
$q_t^{\HT}$ to either $+\infty$ or $-\infty$, yielding training-conditional miscoverage probability \(0\) or \(1\), respectively; when $I_t=0$, it chooses the empirical quantile
$\mathsf{quantile}_t(1-\alpha)$. Write
\begin{equation}
\tccvg^{\CP}(t)=1-\F\bigl(\mathsf{quantile}_t(1-\alpha)\bigr)
\end{equation}
for the training-conditional miscoverage probability of the baseline method $\mathsf{quantile}_t(1-\alpha)$, computed from all
past scores.
By construction, the event $\{I_t=1\}$ is $\mathcal F_{t-1}$-measurable.

In the sequel, we intend to show that the expected number of times at which truncation occurs is at least of order
$T^{\alt}$. Each such time contributes a fixed positive amount to the squared error in the training-conditional miscoverage probability.

\paragraph{Step 1: lower bounding the cumulative expected $\ell_1$ coverage error.} 
In view of \citet[Lemma~C.1]{gui2026}, the hard-truncation rule
\eqref{eq:hard-truncation} satisfies, for an arbitrary data stream,
\begin{equation}
|\cvgerr(1,t)|\le ct^{1-\alt},\qquad t\ge1,
\label{eq:ht-prefix-bound}
\end{equation}
where $c\geq 1/2$ is the constant used in \eqref{eq:hard-truncation}. 
Applying the symmetric case of \citet[Theorem~A.1]{gui2026} to the
population score-quantile oracle, and using \eqref{eq:ht-prefix-bound}
and \eqref{eq:disagreement}, we can show that 
\begin{equation}
\sum_{t=1}^{T}\E\bigl[|\tccvg^{\HT}(t)-\alpha|\bigr]
=\Omega\bigl(T^{\alt}\bigr).
\label{eq:ht-required-l1}
\end{equation}

\paragraph{Step 2: lower bounding the number of truncation times.}
Under the i.i.d.~setting considered herein,  $\F(s_1),\F(s_2),\ldots$ are i.i.d.\ $\mathsf{Unif}(0,1)$,
and $\mathsf{quantile}_t(1-\alpha)$ (cf.~\eqref{eq:quantile-map}) selects the
$\lceil t(1-\alpha)\rceil$-th order statistic of the $t-1$ past scores
augmented by $+\infty$. Repeating the same moment calculation as in the proof of
Theorem~\ref{thm:upper}, we derive
\begin{align}
\E\bigl[\big(\tccvg^{\CP}(t)-\alpha\big)^2\bigr]
&=\frac{\lceil t(1-\alpha)\rceil\bigl(t-\lceil t(1-\alpha)\rceil\bigr)}{t^2(t+1)}
 +\left(\frac{\lceil t(1-\alpha)\rceil}{t}-(1-\alpha)\right)^2\nonumber\\*
&\le\frac1{4(t+1)}+\frac1{t^2},
\label{eq:ht-baseline-mse}
\end{align}
which, taken together with the Cauchy-Schwarz inequality, yields
\begin{equation}
\sum_{t=1}^{T}\E\bigl[|\tccvg^{\CP}(t)-\alpha|\bigr]
\le 
\sum_{t=1}^{T}\sqrt{\E\bigl[|\tccvg^{\CP}(t)-\alpha|^2\bigr]}
\le\sum_{t=1}^{T}\left(\frac1{2\sqrt{t+1}}+\frac1t\right)
\leq 3\sqrt T.
\label{eq:ht-baseline-l1}
\end{equation}

Moreover, on the event $\{I_t=0\}$, the hard-truncation rule coincides with this baseline;
on $\{I_t=1\}$, its absolute training-conditional error is at most one. It then follows that
\[
|\tccvg^{\HT}(t)-\alpha|
\le |\tccvg^{\CP}(t)-\alpha|+I_t.
\]
Combine this with
\eqref{eq:ht-required-l1}-\eqref{eq:ht-baseline-l1} to obtain
\begin{align}
\sum_{t=1}^{T}\P(I_t=1)
&=
\sum_{t=1}^{T}\E[I_t]
\ge \sum_{t=1}^{T}\E\bigl[|\tccvg^{\HT}(t)-\alpha|\bigr]
 -\sum_{t=1}^{T}\E\bigl[|\tccvg^{\CP}(t)-\alpha|\bigr]
\notag\\
&\geq \Omega\bigl(T^{\alt}\bigr) - 3\sqrt{T}=\Omega\bigl(T^{\alt}\bigr),
\label{eq:ht-forcing-count}
\end{align}
given the assumption that $\alt>1/2$.

\paragraph{Step 3: lower bounding the mean squared coverage error.}
On the event $\{I_t=1\}$, the hard-truncation rule sets
$q_t^{\HT}$ to either $+\infty$ or $-\infty$, which results in a full or empty prediction set and, as a result,
\[
\bigl(\tccvg^{\HT}(t)-\alpha\bigr)^2
=\begin{cases}
\alpha^2,&\text{if }q_t^{\HT}=+\infty,\\
(1-\alpha)^2,&\text{if }q_t^{\HT}=-\infty.
\end{cases}
\]
This immediately implies that, on the event $\{I_t=1\}$, one has
\[
\bigl(\tccvg^{\HT}(t)-\alpha\bigr)^2
\ge \min\{\alpha^2,(1-\alpha)^2\}.
\]
Taking this lower bound together with~\eqref{eq:ht-forcing-count} yields
\begin{align*}
\frac1T\sum_{t=1}^{T}\E\bigl[\big(\tccvg^{\HT}(t)-\alpha\big)^2\bigr]
&\ge \frac{\min\{\alpha^2,(1-\alpha)^2\}}{T}
 \sum_{t=1}^{T}\P(I_t=1)=\Omega\bigl(T^{-(1-\alt)}\bigr),
\end{align*}
thereby establishing the advertised lower bound~\eqref{eq:ht-mse-lower}.

%% file: appendices/04_diagnostics.tex
\section{Additional numerical results}
\label{app:diagnostics}

We use the same $1{,}000$ independent score streams and the same target miscoverage level $\alpha=0.1$ as in Section~\ref{sec:experiments}. We first check the estimated training-conditional MSE for unadjusted CP against its analytic value. We then examine how the comparison between
\CBIC and hard truncation varies with the time horizon, and how the
performance of \ACI depends on its stepsize.

\subsection{Training-conditional MSE of unadjusted CP}

We first verify the accuracy of our Monte Carlo estimates by comparing them with the exact training-conditional MSE of unadjusted CP.
For unadjusted CP in~\eqref{eq:algorithm-numerics}, the empirical quantile selects the $\lceil t(1-\alpha)\rceil$-th smallest element of $\mathcal S_t$. Applying~\eqref{eq:Fqt-moments} with $K_t=\lceil t(1-\alpha)\rceil$ yields
\begin{equation}
\E\Bigl[\bigl(\tccvg(t)-\alpha\bigr)^2\Bigr]
=\frac{\lceil t(1-\alpha)\rceil \bigl(t-\lceil t(1-\alpha)\rceil \bigr)}{t^2(t+1)}
+\left(\frac{\lceil t(1-\alpha)\rceil}{t}-(1-\alpha)\right)^2.
\label{eq:cp-beta-risk}
\end{equation}
When $\lceil t(1-\alpha)\rceil=t$, the threshold is $+\infty$ and~\eqref{eq:cp-beta-risk} reduces to $\alpha^2$. Averaging~\eqref{eq:cp-beta-risk} over $t=1,\ldots,500{,}000$ gives $2.103\times10^{-6}$. The simulated Overall MSE is $2.119\times10^{-6}$. The difference is $0.45$ Monte Carlo standard errors.

\subsection{Local training-conditional MSE and the effect of the horizon}

\begin{figure}[!htb]
\centering
\includegraphics[width=\linewidth]{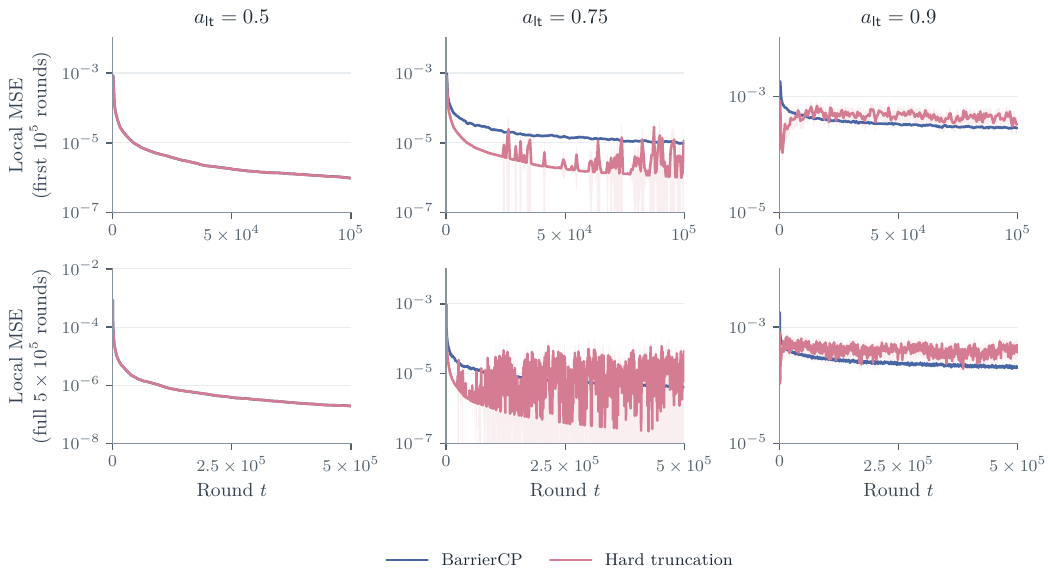}
\caption{Local training-conditional MSE for \CBIC and hard truncation on the same $1{,}000$ score streams. Columns correspond to $\alt=0.5,0.75,0.9$. The top row shows the first $100{,}000$ observations in each stream and the bottom row shows all $500{,}000$. Each point represents a block of $500$ time instances. Shaded bands show pointwise $95\%$ Monte Carlo intervals across streams, clipped at the lower limit of the logarithmic axis.}
\label{fig:local-risk}
\end{figure}

To see when the performance of \CBIC and hard truncation diverges, we complement the time averages in Figure~\ref{fig:main-experiment} with the \emph{local MSE} over nonoverlapping blocks of $500$ time instances. For a block ending at $t\in\{500,1{,}000,\ldots,500{,}000\}$, the local MSE is
\[
\frac{1}{1000\cdot 500}\sum_{r=1}^{1000}\sum_{j=t-499}^{t}
\bigl(\tccvg_r(j)-\alpha\bigr)^2.
\]
Figure~\ref{fig:local-risk} shows that the local MSE curves for the two
methods nearly coincide when $\alt=0.5$. At $\alt=0.9$, \CBIC has lower
local MSE in most blocks. The comparison is mixed when $\alt=0.75$:
hard truncation has lower local MSE in $190$ of the first $200$ blocks,
whereas \CBIC has lower local MSE in $342$ of the last $500$ blocks.

To compare these results with Table~\ref{tab:main-results}, we recompute the metrics using only the first \(100{,}000\) scores from each stream. Table~\ref{tab:100k} reports the results at this shorter horizon. In both tables, Late-stage MSE is averaged over the second half of the corresponding horizon. 

\begin{table}[!htbp]
\centering\small
\setlength{\tabcolsep}{5pt}
\begin{tabular*}{\linewidth}{@{\extracolsep{\fill}}clrrrr@{}}
\toprule
$\alt$ & Method & LTC error & Overall MSE & Late-stage MSE & Full/empty count\\
\midrule
0.5 & Hard truncation & $4.007\!\times\!10^{-3}$ & $\boldsymbol{9.038\!\times\!10^{-6}}$ & $\boldsymbol{1.313\!\times\!10^{-6}}$ & 0\\
    & \CBIC & $\boldsymbol{3.877\!\times\!10^{-3}}$ & $9.063\!\times\!10^{-6}$ & $1.317\!\times\!10^{-6}$ & 0\\
\addlinespace[3pt]
0.75 & Hard truncation & $2.843\!\times\!10^{-3}$ & $\boldsymbol{1.056\!\times\!10^{-5}}$ & $\boldsymbol{3.563\!\times\!10^{-6}}$ & $2.743$\\
     & \CBIC & $\boldsymbol{6.530\!\times\!10^{-4}}$ & $2.597\!\times\!10^{-5}$ & $1.201\!\times\!10^{-5}$ & 0\\
\addlinespace[3pt]
0.9 & Hard truncation & $5.050\!\times\!10^{-4}$ & $4.584\!\times\!10^{-4}$ & $4.445\!\times\!10^{-4}$ & $479.678$\\
    & \CBIC & $\boldsymbol{1.350\!\times\!10^{-4}}$ & $\boldsymbol{3.636\!\times\!10^{-4}}$ & $\boldsymbol{3.032\!\times\!10^{-4}}$ & $0.023$\\
\bottomrule
\end{tabular*}
\caption{Long-term coverage error and training-conditional MSE at $T=100{,}000$. Late-stage MSE averages over $t=50{,}001,\ldots,100{,}000$. We use the LTC error in~\eqref{eq:empirical-maximum} and the same definition of Full/empty count as in Table~\ref{tab:main-results}. Boldface marks the smaller value in each error column for each $\alt$.}
\label{tab:100k}
\end{table}

At $\alt=0.75$, hard truncation yields smaller values of both MSE metrics at $T=100{,}000$, and \CBIC yields smaller values at $T=500{,}000$. Table~\ref{tab:ratios} compares the two methods by dividing the MSE of \CBIC by that of hard truncation for each metric. At the longer horizon, the $95\%$ Monte Carlo interval includes $1$ for Overall MSE and lies entirely below $1$ for Late-stage MSE. At $\alt=0.9$, both intervals lie below $1$ at both horizons.

\begin{table}[!htbp]
\centering\small
\begin{tabular*}{\linewidth}{@{\extracolsep{\fill}}rcrr@{}}
\toprule
Horizon $T$ & $\alt$ & Overall MSE ratio [95\% CI] & Late-stage MSE ratio [95\% CI]\\
\midrule
$100{,}000$ & 0.5 & $1.003\ [1.000,1.006]$ & $1.004\ [0.997,1.010]$\\
        & 0.75 & $2.460\ [2.184,2.770]$ & $3.369\ [2.100,5.407]$\\
        & 0.9 & $0.793\ [0.749,0.840]$ & $0.682\ [0.633,0.735]$\\
\addlinespace[3pt]
$500{,}000$ & 0.5 & $1.003\ [1.000,1.005]$ & $1.002\ [0.995,1.008]$\\
        & 0.75 & $0.848\ [0.653,1.099]$ & $0.387\ [0.266,0.562]$\\
        & 0.9 & $0.638\ [0.619,0.659]$ & $0.562\ [0.537,0.588]$\\
\bottomrule
\end{tabular*}
\caption{Training-conditional MSE of \CBIC divided by that of hard truncation. We average each method's squared errors across streams before taking the ratio. Values below $1$ favor \CBIC. We compute pointwise $95\%$ Monte Carlo intervals by applying the delta method to the log ratio, pairing the two methods within each stream. The two lower endpoints displayed as $1.000$ are slightly above $1$ before rounding.}
\label{tab:ratios}
\end{table}

\FloatBarrier
Table~\ref{tab:scaled-product} examines how the two errors vary jointly with $T$.
We multiply the LTC error~\eqref{eq:empirical-maximum} by the square root of
Overall MSE~\eqref{eq:empirical-mse} and scale by $T$ to reflect the boundary
$\alt+\atc=1$. At $\alt=0.75$ and $0.9$, the scaled product remains relatively
stable for \CBIC and increases for hard truncation across the five horizons.

\begin{table}[!htbp]
\centering\small
\begin{tabular*}{\linewidth}{@{\extracolsep{\fill}}clrrrrr@{}}
\toprule
& & \multicolumn{5}{c}{Horizon $T$}\\
\cmidrule(l){3-7}
$\alt$ & Method & $100{,}000$ & $200{,}000$ & $300{,}000$ & $400{,}000$ & $500{,}000$\\
\midrule
0.5 & Hard truncation & $1.205$ & $1.312$ & $1.371$ & $1.335$ & $1.206$\\
     & \CBIC & $1.167$ & $1.256$ & $1.306$ & $1.264$ & $1.142$\\
     & \ACI (constant stepsize) & $0.387$ & $0.387$ & $0.387$ & $0.392$ & $0.392$\\
     & \ACI (decaying stepsize) & $\boldsymbol{0.356}$ & $\boldsymbol{0.361}$ & $\boldsymbol{0.384}$ & $\boldsymbol{0.355}$ & $\boldsymbol{0.363}$\\
\addlinespace[3pt]
0.75 & Hard truncation & $0.924$ & $1.064$ & $1.216$ & $1.321$ & $1.456$\\
     & \CBIC & $0.333$ & $\boldsymbol{0.313}$ & $0.339$ & $\boldsymbol{0.312}$ & $0.312$\\
     & \ACI (constant stepsize) & $0.387$ & $0.387$ & $0.387$ & $0.392$ & $0.392$\\
     & \ACI (decaying stepsize) & $\boldsymbol{0.304}$ & $0.318$ & $\boldsymbol{0.327}$ & $0.317$ & $\boldsymbol{0.308}$\\
\addlinespace[3pt]
0.9 & Hard truncation & $1.081$ & $1.117$ & $1.160$ & $1.177$ & $1.197$\\
     & \CBIC & $\boldsymbol{0.257}$ & $\boldsymbol{0.278}$ & $\boldsymbol{0.268}$ & $\boldsymbol{0.265}$ & $\boldsymbol{0.272}$\\
     & \ACI (constant stepsize) & $0.387$ & $0.387$ & $0.387$ & $0.392$ & $0.392$\\
     & \ACI (decaying stepsize) & $0.357$ & $0.345$ & $0.338$ & $0.355$ & $0.351$\\
\bottomrule
\end{tabular*}
\caption{Scaled product $T\times\text{LTC error}\times\sqrt{\text{Overall MSE}}$ computed from unrounded values. Boldface marks the minimum for each pair $(\alt,T)$.}
\label{tab:scaled-product}
\end{table}

\subsection{Log--log slopes of the time-average training-conditional MSE}
\label{app:mse-slopes}

For $\alt=0.75$ and $0.9$, we fit a line to the logarithm of the
time-average training-conditional MSE as a function of $\log T$
at $49$ horizons between $250{,}000$ and $500{,}000$.
At each $T$, we take the logarithm after averaging over the
$1{,}000$ streams and times $1,\ldots,T$ as in~\eqref{eq:empirical-mse}.
We form $95\%$ percentile intervals from $5{,}000$ bootstrap samples,
resampling entire streams jointly across methods and horizons.

\begin{figure}[!htb]
\centering
\includegraphics[width=.92\linewidth]{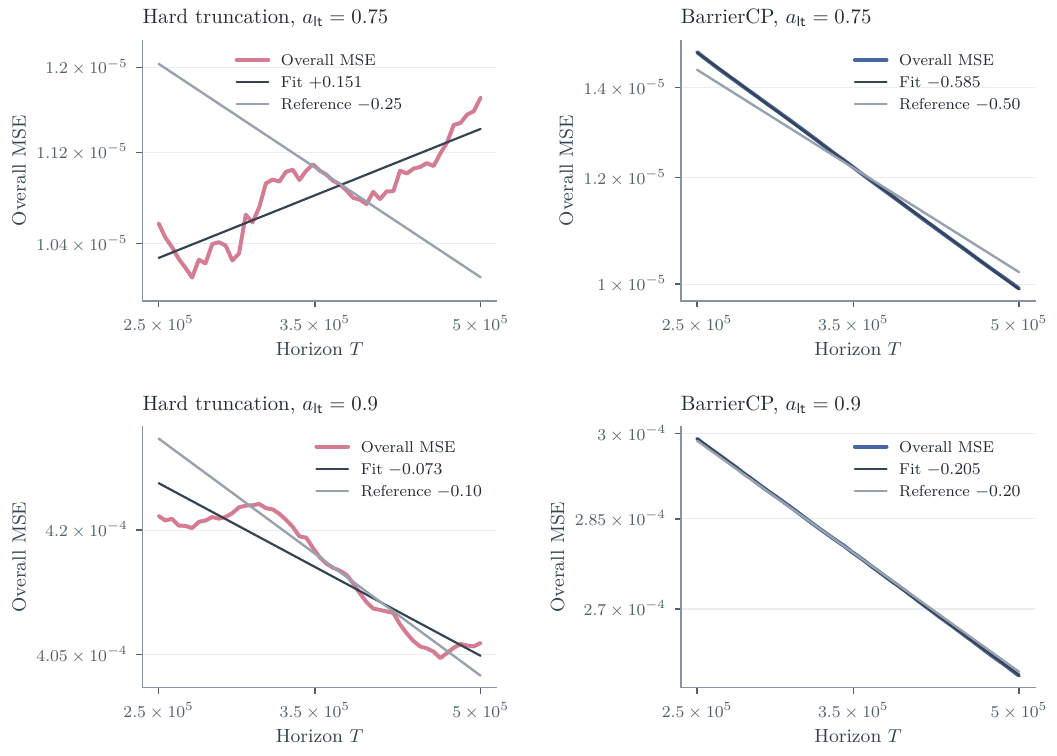}
\caption{Time-average training-conditional MSE for hard truncation
(left) and \CBIC (right) at $\alt=0.75$ (top) and $0.9$ (bottom).
The dark lines show the least-squares fits. The light gray lines
have the reference slopes in Table~\ref{tab:slopes} and are shifted
vertically for comparison.}
\label{fig:slopes}
\end{figure}

For these values of $\alt$, squaring the bound in
Theorem~\ref{thm:upper} and averaging over time give an upper bound
of order $T^{-2(1-\alt)}$ for \CBIC.
Squaring~\eqref{eq:ht-mse-lower} gives a lower bound of order
$T^{-(1-\alt)}$ for hard truncation.
We therefore use $-2(1-\alt)$ and $-(1-\alt)$ as the respective
reference slopes in Figure~\ref{fig:slopes} and Table~\ref{tab:slopes}.
These reference slopes correspond to the exponents in the
one-sided asymptotic bounds and need not coincide with the fitted
slopes over a finite range of horizons.

\begin{table}[!htbp]
\centering\small
\begin{tabular*}{\linewidth}{@{\extracolsep{\fill}}clrrr@{}}
\toprule
$\alt$ & Method & Fitted slope & 95\% bootstrap interval & Reference slope\\
\midrule
0.75 & Hard truncation & $0.151$ & $[-0.222,0.573]$ & $-0.25$\\
     & \CBIC & $-0.585$ & $[-0.593,-0.577]$ & $-0.50$\\
\addlinespace[3pt]
0.9 & Hard truncation & $-0.073$ & $[-0.116,-0.028]$ & $-0.10$\\
    & \CBIC & $-0.205$ & $[-0.207,-0.203]$ & $-0.20$\\
\bottomrule
\end{tabular*}
\caption{Fitted log--log slopes of the time-average
training-conditional MSE over $T\in[250{,}000,500{,}000]$.
The bootstrap intervals quantify Monte Carlo uncertainty in the
slope over this range of horizons.}
\label{tab:slopes}
\end{table}

At $\alt=0.9$, the fitted slopes for both methods are close to
their respective reference values. At $\alt=0.75$, the time-average
training-conditional MSE of \CBIC decays slightly faster than the
reference rate over the fitted range. Interestingly, hard truncation
exhibits a positive fitted slope of $0.151$, although its $95\%$
bootstrap interval includes zero.

%% file: appendices/05_aci_ablation.tex
\subsection{Sensitivity of \ACI to the stepsize coefficient}
\label{app:aci-ablation}

We examine how the choice of the stepsize coefficient in Section~\ref{sec:experiments} affects the LTC error and the training-conditional MSE of \ACI. We keep $q_1=1$ in~\eqref{eq:ACI-experiment} and set $\eta_t=\eta_0t^{-\rho}$, where $\rho=0$ for constant stepsizes and $\rho=1-\alt$ for decaying stepsizes.

To see why we use $\eta_0=1/15$ in the main experiment, recall that the scores lie in $[0,1]$. The update in~\eqref{eq:ACI-experiment} keeps $q_t$ in $[-\alpha\eta_0,1+(1-\alpha)\eta_0]$. Since the stepsizes are nonincreasing, summation by parts gives
\[
\left|\sum_{t=1}^{s}(e_t-\alpha)\right|
=\left|\frac{q_{s+1}-q_1}{\eta_1}
+\sum_{t=2}^{s}(q_{s+1}-q_t)
\left(\frac{1}{\eta_t}-\frac{1}{\eta_{t-1}}\right)\right|
\le \frac{1+\eta_0}{\eta_s}.
\]
It follows that the LTC error in~\eqref{eq:empirical-maximum} satisfies
\begin{equation}
\max_{1\le r\le 1000}\max_{1\le s\le T}\frac{s}{T}\ltcvg_r(s)
\le \frac{1+\eta_0}{T\eta_T}
=\frac{1+\eta_0}{\eta_0}
\begin{cases}
T^{-1}, & \text{constant stepsizes},\\
T^{-\alt}, & \text{decaying stepsizes}.
\end{cases}
\label{eq:aci-step-budget}
\end{equation}
Thus, $1/15$ is the smallest $\eta_0$ for which the coefficient in~\eqref{eq:aci-step-budget} is at most $16$, the value of $c$ used for \CBIC and hard truncation.

\begin{figure}[!htbp]
\centering
\includegraphics[width=.81\linewidth]{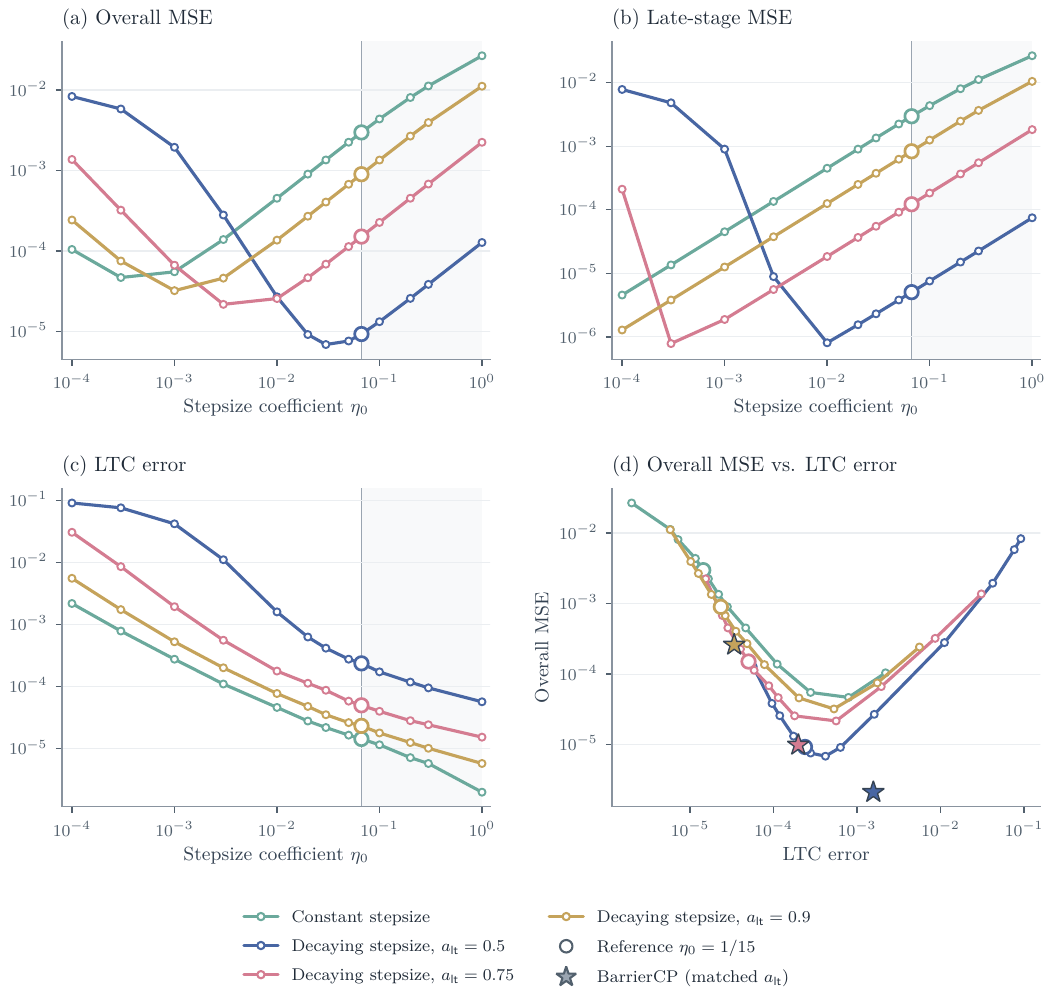}
\caption{Sensitivity of \ACI to $\eta_0$ at $T=500{,}000$. Panels (a)--(c) show Overall MSE, Late-stage MSE and LTC error. Large circles mark $\eta_0=1/15$. Gray shading indicates $\eta_0\ge1/15$, and colored bands show pointwise $95\%$ Monte Carlo intervals across streams. Panel (d) plots Overall MSE against LTC error. Each star denotes \CBIC and matches the color of \ACI with decaying stepsizes at the same $\alt$.}
\label{fig:aci-ablation}
\end{figure}

We consider one constant and three decaying stepsize schedules, the latter corresponding to $\alt\in\{0.5,0.75,0.9\}$. We evaluate all $52$ settings on the same $1{,}000$ streams through $T=500{,}000$, varying the coefficient over the grid
\[
\eta_0\in\{0.0001,\,0.0003,\,0.001,\,0.003,\,0.01,\,0.02,\,0.03,\,0.05,\,1/15,\,0.1,\,0.2,\,0.3,\,1\}.
\]

As $\eta_0$ increases, the LTC error decreases for all four schedules (Figure~\ref{fig:aci-ablation}). The Overall MSE initially decreases and then increases. Among the tested values $\eta_0\ge1/15$, the choice $\eta_0=1/15$ gives the smallest Overall MSE for each schedule. Over the full grid, the coefficient minimizing Overall MSE is below $1/15$ in all four cases, and the coefficient minimizing Late-stage MSE is smaller still.

\begin{table}[!htbp]
\centering\small
\setlength{\tabcolsep}{4pt}
\begin{tabular*}{\linewidth}{@{\extracolsep{\fill}}lrrrrr@{}}
\toprule
\ACI schedule & $\eta_0$ & LTC error & Overall MSE & Reduction factor & $(1+\eta_0)/\eta_0$\\
\midrule
Constant stepsize & $0.0003$ & $7.896\!\times\!10^{-4}$ & $4.675\!\times\!10^{-5}$ & $63.49$ & $3334.3$\\
Decaying stepsize, $\alt=0.5$ & $0.03$ & $4.184\!\times\!10^{-4}$ & $6.874\!\times\!10^{-6}$ & $1.35$ & $34.3$\\
Decaying stepsize, $\alt=0.75$ & $0.003$ & $5.616\!\times\!10^{-4}$ & $2.170\!\times\!10^{-5}$ & $6.95$ & $334.3$\\
Decaying stepsize, $\alt=0.9$ & $0.001$ & $5.296\!\times\!10^{-4}$ & $3.211\!\times\!10^{-5}$ & $27.96$ & $1001.0$\\
\bottomrule
\end{tabular*}
\caption{Results for the coefficient that minimizes Overall MSE among the $13$ values tested for each \ACI schedule. The reduction factor is the Overall MSE at $\eta_0=1/15$ divided by that at the selected coefficient. The last column gives the coefficient in the LTC bound~\eqref{eq:aci-step-budget}. We use the same streams to select and evaluate each coefficient.}
\label{tab:aci-ablation}
\end{table}

\FloatBarrier

Table~\ref{tab:aci-ablation} and Figure~\ref{fig:aci-ablation}(d) show how the choice of $\eta_0$ affects the comparison with \CBIC. At $\alt=0.9$, \ACI with decaying stepsizes has a larger Overall MSE than \CBIC at $\eta_0=1/15$ and a smaller one at $\eta_0=0.001$. At the latter value, however, its LTC error is $5.296\times10^{-4}$, exceeding the prescribed $16T^{-\alt}\approx1.189\times10^{-4}$. The LTC error of \CBIC remains below this value.